\pdfoutput=1
\documentclass[10pt,letterpaper]{article}
\usepackage[T1]{fontenc}
\usepackage{arxiv}
\usepackage{microtype,graphicx,booktabs}
\usepackage{amsmath,amssymb,mathtools,amsthm}
\usepackage{algorithm,algorithmic}
\usepackage[authoryear,square,comma]{natbib}
\setcitestyle{authoryear,square,citesep={,},aysep={,},yysep={,}}
\usepackage{xcolor,xurl}
\definecolor{refblue}{RGB}{22,63,117}
\usepackage[colorlinks,linkcolor=refblue,citecolor=refblue,urlcolor=refblue]{hyperref}
\hypersetup{pdftitle={Adaptive Variance Reduction under Heavy-Tailed Gradient Noise},
  pdfauthor={Wei Jiang},
  pdfkeywords={Stochastic optimization, variance reduction, heavy-tailed noise}}
\renewcommand{\shorttitle}{Adaptive Variance Reduction under Heavy-Tailed Gradient Noise}

\theoremstyle{plain}
\newtheorem{theorem}{Theorem}
\newtheorem{lemma}{Lemma}
\newtheorem{corollary}{Corollary}
\newtheorem{proposition}{Proposition}
\theoremstyle{definition}
\newtheorem{assumption}{Assumption}

\newcommand{\E}{\mathbb{E}}
\newcommand{\R}{\mathbb{R}}
\newcommand{\cO}{\mathcal{O}}
\newcommand{\eps}{\epsilon}
\newcommand{\Df}{\Delta_f}
\newcommand{\norm}[1]{\left\lVert #1\right\rVert}
\newcommand{\inner}[2]{\langle #1,#2\rangle}
\newcommand{\gn}[1]{\|\nabla f(#1)\|}
\newcommand{\hatg}{\widehat{G}}
\newcommand{\gradRMS}[1]{\big(\E[\gn{#1}^2]\big)^{1/2}}
\newcommand{\pp}{\mathbb{P}}
\newcommand{\op}{\mathrm{op}}
\newcommand{\algref}[1]{Algorithm~\ref{#1}}
\newcommand{\thmref}[1]{Theorem~\ref{#1}}
\newcommand{\lemref}[1]{Lemma~\ref{#1}}
\newcommand{\appref}[1]{Appendix~\ref{#1}}
\newcommand{\asmref}[1]{Assumption~\ref{#1}}
\newcommand{\eqn}[1]{(\ref{#1})}

\title{Adaptive Variance Reduction\\under Heavy-Tailed Gradient Noise}
\author{Wei Jiang\\
  School of Computer Science and Engineering\\
  Nanjing University of Science and Technology, Nanjing, China}
\date{}

\begin{document}
\maketitle

\begin{abstract}
In this paper, we investigate adaptive variance reduction for stochastic non-convex optimization under heavy-tailed gradient noise.
In stochastic optimization, even if a stochastic gradient has infinite variance, the difference between two stochastic gradients computed with the same sample may have bounded variance.
To address this, we maintain several momentum estimators with and without variance reduction and use the same pair of stochastic gradients to compare and update them.
As a result, our method attains the optimal gradient complexity without knowing the smoothness parameter, the moment orders of the gradient noise and its difference, or the corresponding moment bounds.
We also establish a matching lower bound for randomized algorithms, indicating that the proposed method is optimal.
\end{abstract}

\section{Introduction}\label{sec:intro}

In this paper, we consider the following stochastic optimization problem
\begin{equation}\label{eq:opt}
  \min_{x\in\R^d} f(x)=\E_{\xi}[f(x;\xi)],
\end{equation}
where $f$ is a smooth and possibly non-convex function.
We can only access an unbiased estimate of $\nabla f(x)$, denoted by $\nabla f(x;\xi)$, where $\xi$ is a random sample.
Our goal is to find a point $x$ such that $\E[\gn{x}^2]\le\eps^2$ with as few stochastic gradient evaluations as possible.

Under the bounded variance assumption, stochastic gradient descent (SGD) requires $\cO(\eps^{-4})$ gradient evaluations to attain the above goal \citep{ghadimi2013stochastic}.
To improve the complexity, variance reduction methods \citep{fang2018spider,cutkosky2019momentum} utilize the difference
\begin{equation}\label{eq:pair}
  \nabla f(x;\xi)-\nabla f(y;\xi)
\end{equation}
to estimate the change of the gradient.
Under the additional average smoothness assumption, the gradient complexity can be improved to $\cO(\eps^{-3})$ \citep{li2021page}, which is optimal up to constant factors \citep{arjevani2023lower}.

An interesting property of \eqn{eq:pair} is that its variance can be small even when the variance of $\nabla f(x;\xi)$ is infinite.
For example, consider
\[
  f(x;\xi)=f(x)+\inner{\xi}{x},
\]
where $\E[\xi]=0$, $\E[\|\xi\|^{3/2}]<\infty$ and $\E[\|\xi\|^2]=\infty$.
For any $x$, the stochastic gradient is $\nabla f(x)+\xi$.
However, by using the same sample at $x$ and $y$, we obtain $\nabla f(x)-\nabla f(y)$ exactly.
In this case, once we have an accurate estimate of the gradient at the initial point, we can use \eqn{eq:pair} to estimate all the subsequent gradients with the same accuracy.

For general heavy-tailed noise, the accuracy of \eqn{eq:pair} depends on how much noise is canceled.
To characterize this property, \citet{fradin2026tight} consider two different moment orders, i.e., $p\in(1,2]$ for the gradient noise and $q\in[1,2]$ for the difference of the noise at two points.
With the knowledge of the problem parameters, they show that one can choose between normalized momentum and its variance reduction variant to attain the optimal complexity.
For example, when $p=3/2$, the complexity improves from $\cO(\eps^{-5})$ to $\cO(\eps^{-7/2})$ as $q$ increases from $1$ to $2$.

In practice, it is difficult to know $p$ and $q$.
Even if both are given, the choice of the estimator and its momentum parameter still depends on the two noise bounds.
\citet[Theorem~4.4]{fradin2026tight} also provide a convergence guarantee when $p$ and $q$ are unknown.
However, for $p=3/2$, the term $\cO(T^{-1/6})$ in their bound on the average gradient norm remains the same for all $q$, where $T$ is the number of iterations.
Hence, a natural question is

\begin{quote}
\emph{Can we attain the optimal complexity without knowing the two moment orders or the noise bounds?}
\end{quote}

We give an affirmative answer to the above question.
Our basic idea is to maintain both the momentum estimator and the variance reduction estimator with different momentum parameters along the same sequence of iterates.
In each iteration, we first update the decision variable using a weighted average of the normalized estimators.
Then, we draw a sample and use it to evaluate the quality of each direction and update all the estimators.
In this way, we only need two stochastic gradient evaluations in each iteration, regardless of the number of estimators.

Two difficulties remain in the analysis.
First, the number of estimators increases with $T$.
Assigning them the same initial weight introduces an additional logarithmic term in the comparison with a single estimator.
We show that the estimators which average more gradients should be assigned larger initial weights.
Second, for $p<2$, even the average of a large batch of stochastic gradients may have infinite variance.
We use an estimate of the gradient norm at the point retained from the previous stage to determine the learning rate.
By comparing a randomly selected iterate with the retained point, we can bound the expected squared gradient norm of the output using only a first moment bound for the selected iterate.
In summary, we make the following contributions.
\begin{enumerate}
\item Given an upper bound on the initial function gap, we obtain the same gradient complexity as the methods with optimally tuned parameters, without knowing the smoothness parameter, the two moment orders or the noise bounds.
Our method does not require the target accuracy or the total number of gradient evaluations.
\item We further remove the requirement on the initial function gap.
The additional factor in the complexity depends only on the gap bound.
We show that some dependence on this bound is necessary even for exact gradients in one dimension when the smoothness parameter is also unknown.
\item We establish a matching lower bound for the first result for arbitrary randomized algorithms.
The lower bound holds even if the algorithm observes both the value and the gradient of a differentiable sample function at each query point.
\end{enumerate}

\section{The Proposed Method}\label{sec:method}

In this section, we first introduce the assumptions used in our analysis.
Then, we present the proposed method and explain how to set the momentum parameters and the learning rate.

\subsection{Assumptions}\label{sec:assumptions}

We use notation $\|\cdot\|$ for the Euclidean norm and $\log$ for the natural logarithm.
For problem~\eqn{eq:opt}, we make the following assumptions.

\begin{assumption}[Smoothness and initial function gap]\label{as:obj}
The function $f$ is differentiable and satisfies
\[
 \|\nabla f(x)-\nabla f(y)\|\le L\|x-y\|,\quad \forall x,y\in\R^d.
\]
Furthermore, $f_*=\inf_x f(x)>-\infty$ and $f(x_0)-f_*\le\Df$, where $x_0$ is the initial point and $L,\Df>0$.
\end{assumption}

\begin{assumption}[Gradient noise]\label{as:noise}
Denote the gradient noise by $z(x;\xi)=\nabla f(x;\xi)-\nabla f(x)$.
For some $p\in(1,2]$ and $\sigma\ge0$, we have
\[
 \E_\xi[z(x;\xi)]=0,\quad
 \E_\xi[\|z(x;\xi)\|^p]\le \sigma^p,\quad \forall x\in\R^d.
\]
\end{assumption}

\begin{assumption}[Gradient noise difference]\label{as:diff}
For some $q\in[1,2]$ and $L_\sigma\ge0$, we have
\begin{equation}\label{eq:diff}
 \E_\xi[\|z(x;\xi)-z(y;\xi)\|^q]\le L_\sigma^q\|x-y\|^q
\end{equation}
for all $x,y\in\R^d$.
\end{assumption}

\asmref{as:diff} is the $(q,L_\sigma)$-similarity assumption of \citet{fradin2026tight}.
For $p=q=2$, we recover the bounded variance and average smoothness assumptions, since
\[
 \E_\xi[\|\nabla f(x;\xi)-\nabla f(y;\xi)\|^2]
 =\|\nabla f(x)-\nabla f(y)\|^2+\E_\xi[\|z(x;\xi)-z(y;\xi)\|^2]
 \le (L^2+L_\sigma^2)\|x-y\|^2.
\]
Both $p<q$ and $p>q$ are allowed.
For example, in one dimension, let
\[
 f(x;\xi)=f(x)+a x+c\,\frac{1-\cos(w x)}{w},
\]
where $\xi=(a,c,w)$, $a$ has zero mean, $c$ is uniform over $\{-1,1\}$, and $w\ge1$.
The three random variables are independent.
The gradient noise is $a+c\sin(wx)$.
Its $p$th moment is bounded if $\E[|a|^p]<\infty$.
On the other hand,
\[
 |z(x;\xi)-z(y;\xi)|=|\sin(wx)-\sin(wy)|\le w|x-y|.
\]
Hence, if $\E[w^q]<\infty$, \eqn{eq:diff} holds with $L_\sigma=(\E[w^q])^{1/q}$.
Thus, we can vary the two moment orders separately by choosing the distributions of $a$ and $w$.

\subsection{Momentum and Variance Reduction}\label{sec:estimators}

Consider a sequence of iterates satisfying $\|x_{t+1}-x_t\|\le\eta$.
After obtaining $x_{t+1}$, we draw $\xi_t$ and compute
\begin{equation}\label{eq:yz}
 Y_t=\nabla f(x_t;\xi_t),\qquad
 Z_t=\nabla f(x_{t+1};\xi_t)-\nabla f(x_t;\xi_t).
\end{equation}
For an integer $s\ge1$, let $\beta_{t,s}=1/\min\{t,s\}$.
Starting from $u_{1,s}=v_{1,s}=0$, we update the two estimators by
\begin{align}
 u_{t+1,s}&=(1-\beta_{t,s})u_{t,s}+\beta_{t,s}Y_t,\label{eq:u}\\
 v_{t+1,s}&=(1-\beta_{t,s})v_{t,s}+\beta_{t,s}Y_t+Z_t.\label{eq:v}
\end{align}
The first one is the momentum estimator.
For $t\le s$, $u_{t+1,s}$ is simply the average of $Y_1,\ldots,Y_t$.
For $t>s$, it becomes a moving average with a fixed momentum parameter $1/s$.
The second one is the STORM estimator \citep{cutkosky2019momentum}, since \eqn{eq:v} can be rewritten as
\[
 v_{t+1,s}=\nabla f(x_{t+1};\xi_t)+(1-\beta_{t,s})(v_{t,s}-\nabla f(x_t;\xi_t)).
\]

To see how to choose $s$, let $h=p/(p-1)$.
We will show in \lemref{lem:tracking} that for $t\ge s$,
\[
 \E[\|u_{t+1,s}-\nabla f(x_{t+1})\|]
   \le \frac{2\sigma}{s^{1/h}}+L\eta s,\qquad
 \E[\|v_{t+1,s}-\nabla f(x_{t+1})\|]
   \le \frac{2\sigma}{s^{1/h}}+2L_\sigma\eta s^{1/q}.
\]
A large $s$ reduces the first term in both bounds.
However, the second term of the momentum estimator increases linearly with $s$, since the previous gradients are evaluated at different points.
By adding $Z_t$, we only need to control the noise in the gradient difference, yielding a smaller order of $s^{1/q}$ for $q>1$.
On the other hand, if $L_\sigma$ is very large, the momentum estimator can be preferable.

\subsection{Adaptive Selection of the Update Direction}\label{sec:mix}

As $p,q,L,\sigma$ and $L_\sigma$ are unknown, it is difficult to decide which estimator to use and how to set $s$.
Consider a stage of $T$ iterations, where $T$ is a power of two.
For now, we fix the starting point and the learning rate $\eta$.
We maintain both estimators for
\begin{equation}\label{eq:scales}
 s_j=T/2^j,\quad j=0,1,\ldots,\log_2 T.
\end{equation}
We index all the $2(1+\log_2 T)$ estimators by $i$, and denote the normalized direction of the $i$th estimator by $d_{t,i}$.
We set $d_{t,i}=0$ if the estimator is zero.
At time step $t$, we update the decision variable by
\begin{equation}\label{eq:update}
 d_t=\sum_i w_{t,i}d_{t,i},\qquad
 x_{t+1}=x_t-\eta d_t,
\end{equation}
where $w_{t,i}$ are nonnegative and sum up to $1$.
Note that we normalize each estimator before taking the weighted average.
We directly use $d_t$ in \eqn{eq:update}, and thus have $\|x_{t+1}-x_t\|\le\eta$.

Next, we describe how to determine $w_{t,i}$.
By smoothness and \eqn{eq:update}, we have
\[
 f(x_{t+1})\le f(x_t)-\eta\inner{\nabla f(x_t)}{d_t}+\frac{L\eta^2}{2}
 =f(x_t)-\eta\sum_i w_{t,i}\inner{\nabla f(x_t)}{d_{t,i}}+\frac{L\eta^2}{2}.
\]
Thus, we prefer a direction with a larger inner product with $\nabla f(x_t)$.
Although the gradient is unknown, we can use $\inner{Y_t}{d_{t,i}}$ to evaluate each direction.
Since all the directions are determined before sampling $\xi_t$, we have
\begin{equation}\label{eq:score-identity}
 \E[\inner{Y_t}{d_{t,i}}]=\E[\inner{\nabla f(x_t)}{d_{t,i}}].
\end{equation}

Motivated by the exponential weighting method in online learning \citep{cesa2007improved,orabona2018scale}, we set
\begin{equation}\label{eq:prior}
 w_{1,i}=\pi_i=\frac{(1+j)^{-2}}{2\sum_{k=0}^{\log_2 T}(1+k)^{-2}}
\end{equation}
for each of the two estimators with $s=s_j$.
After obtaining $Y_t$, we compute
\begin{equation}\label{eq:weights}
 r_{t,i}=\sum_{k=1}^t\inner{Y_k}{d_{k,i}},\qquad
 A_t=\sqrt{\sum_{k=1}^t\|Y_k\|^2},\qquad
 w_{t+1,i}=\frac{\pi_i\exp(r_{t,i}/A_t)}{\sum_l\pi_l\exp(r_{t,l}/A_t)}.
\end{equation}
When $A_t=0$, we set $w_{t+1,i}=\pi_i$.
We use the same $Y_t$ for all the scores and momentum updates.

\subsection{Learning Rate and Output Selection}\label{sec:stage}

\begin{algorithm}[t]
\caption{Adaptive Variance Reduction}\label{alg:main}
\begin{algorithmic}[1]
\STATE \textbf{Input} Initial point $x_0$ and upper bound $b$ on the initial function gap
\STATE \textbf{Function} $\hatg_n(x)$
\STATE \quad Draw $n$ fresh stochastic gradients at $x$ and form five consecutive groups of size $\lfloor n/5\rfloor$
\STATE \quad Let $a_1,\ldots,a_5$ be the group averages and \textbf{return} $\operatorname{median}\{\|a_1\|,\ldots,\|a_5\|\}$
\STATE \textbf{end function}
\STATE Set $y=x_0$
\FOR{$T=16,32,64,\ldots$}
  \STATE Compute $H=\hatg_T(y)$
  \IF{$H>0$}
    \STATE Set $x_1=x_0$, $\eta=16b/(TH)$ and $s_j=T/2^j$ for $j=0,\ldots,\log_2 T$
    \STATE Set $u_{1,s}=v_{1,s}=0$ for each $s=s_j$ and index the $2(1+\log_2 T)$ estimators by $i$
    \STATE Set $w_{1,i}=\pi_i=\dfrac{(1+j)^{-2}}{2\sum_{k=0}^{\log_2 T}(1+k)^{-2}}$ for both estimators with $s=s_j$
    \STATE Initialize $r_{0,i}=0$ for all $i$ and $A_0=0$
    \FOR{$t=1$ to $T$}
      \STATE Divide each estimator by its norm to obtain $d_{t,i}$, with $d_{t,i}=0$ for a zero estimator
      \STATE Set $d_t=\sum_i w_{t,i}d_{t,i}$ and $x_{t+1}=x_t-\eta d_t$
      \STATE Draw $\xi_t$ and compute $Y_t=\nabla f(x_t;\xi_t)$ and $Z_t=\nabla f(x_{t+1};\xi_t)-Y_t$
      \STATE Set $r_{t,i}=r_{t-1,i}+\inner{Y_t}{d_{t,i}}$ for all $i$ and $A_t=\sqrt{A_{t-1}^2+\|Y_t\|^2}$
      \STATE Set $w_{t+1,i}=\dfrac{\pi_i\exp(r_{t,i}/A_t)}{\sum_l\pi_l\exp(r_{t,l}/A_t)}$ if $A_t>0$ and $w_{t+1,i}=\pi_i$ otherwise
      \FOR{each $s=s_j$}
        \STATE Set $\beta_{t,s}=1/\min\{t,s\}$
        \STATE $u_{t+1,s}=(1-\beta_{t,s})u_{t,s}+\beta_{t,s}Y_t$
        \STATE $v_{t+1,s}=(1-\beta_{t,s})v_{t,s}+\beta_{t,s}Y_t+Z_t$
      \ENDFOR
    \ENDFOR
    \STATE Choose $\tau$ uniformly from $\{1,\ldots,T\}$ and set $y=x_\tau$ if $\hatg_T(x_\tau)<H$
  \ENDIF
  \STATE Report $y$ after the $4T$ reserved gradient evaluations
\ENDFOR
\end{algorithmic}
\end{algorithm}

We only need to estimate the gradient norm when choosing the learning rate and the output.
Following the idea of median of means \citep{hsu2016loss}, we divide $n$ fresh stochastic gradients at $x$ into five groups of size $\lfloor n/5\rfloor$, ignoring the remaining samples.
Let $a_1,\ldots,a_5$ be the five group averages.
We estimate $\gn{x}$ by
\begin{equation}\label{eq:median}
 \hatg_n(x)=\operatorname{median}\{\|a_1\|,\ldots,\|a_5\|\}.
\end{equation}
Note that we first average the gradients within each group and then take the norm.

The complete method is given in \algref{alg:main}.
We divide the optimization process into stages and double the number of iterations in each stage.
Let $y$ be the point retained from the previous stage and $b=\Df$.
At the beginning of a stage, we compute
\begin{equation}\label{eq:eta}
 H=\hatg_T(y),\qquad \eta=\frac{16b}{TH}\quad\text{if }H>0.
\end{equation}
If $H=0$, we simply retain $y$ and skip the updates.
Otherwise, we restart from $x_1=x_0$.
The reason is that we only know the initial function gap at $x_0$.
By choosing $\eta$ in \eqn{eq:eta}, the term $b/(\eta T)$ in the convergence analysis becomes $H/16$.
Thus, when the estimation error is small, we expect to reduce the gradient norm by a constant factor in one stage.

At the end of the stage, we choose an iterate $x_\tau$ uniformly at random.
We estimate $\gn{x_\tau}$ using $T$ fresh stochastic gradients and compare the estimate with $H$.
Thus we do not need to estimate $\gn{y}$ again.
This step is particularly useful when $H$ underestimates $\gn{y}$ and the learning rate in \eqn{eq:eta} is too large.
To store only one candidate, we can draw $\tau$ before the updates and save $x_\tau$ without using $\tau$ in the updates.

Each stage reserves $T$ gradient evaluations for estimating $\gn{y}$, $2T$ for the updates and $T$ for estimating $\gn{x_\tau}$, i.e., $4T$ in total.
We reserve all $4T$ evaluations even if $H=0$, so the number of completed stages only depends on the budget.
At any given budget $N$, we return the last reported $y$, denoted by $X_N$, or $x_0$ if no stage has been completed.

\section{Convergence Analysis}\label{sec:analysis}

Recall that $h=p/(p-1)$.
For any $N\ge1$ and $b>0$, define
\begin{equation}\label{eq:rate}
 R_N(b)=\min_{1\le s\le N}\left\{\frac{\sigma}{s^{1/h}}+
 \sqrt{\frac{b}{N}\big(L+\min\{Ls,L_\sigma s^{1/q}\}\big)}\right\},
\end{equation}
where the minimum is taken over real numbers $s$.
In the following, $C$ denotes a universal constant and $C_{p,q}$ denotes a constant depending only on $p$ and $q$.
Their values may change from line to line.

\begin{theorem}\label{thm:main}
Under Assumptions~\ref{as:obj}--\ref{as:diff}, for any $b\ge\Df$ and any fixed integer $N\ge1$, \algref{alg:main} guarantees
\begin{equation}\label{eq:main}
 \gradRMS{X_N}\le C_{p,q}R_N(b).
\end{equation}
In particular, for any $\eps>0$, let $b=\Df$ and
\begin{equation}\label{eq:complex}
 D=\frac{L\Df}{\eps^2},\qquad m=\left(\frac{\sigma}{\eps}\right)^h,\qquad
 B(\eps)=1+D+m+D\min\left\{m,\frac{L_\sigma}{L}m^{1/q}\right\}.
\end{equation}
Then $\E[\gn{X_N}^2]\le\eps^2$ for any $N\ge C_{p,q}B(\eps)$.
\end{theorem}

To understand \eqn{eq:complex}, suppose $m\ge1$.
Taking $s=m$ in \eqn{eq:rate} requires $N\ge m$ and makes the first term equal to $\eps$.
To bound the second term by $\eps$, it suffices to use $D(1+m)$ gradient evaluations for momentum or $D(1+(L_\sigma/L)m^{1/q})$ for variance reduction.
Thus, using the gradient difference reduces this part of the bound when $L_\sigma/L<m^{1-1/q}$.

For comparison, consider normalized SGD with momentum \citep[Corollary~18]{hubler2025gradient} and its variance reduction variant \citep[Theorem~4.2]{fradin2026tight}.
With properly chosen parameters, their respective gradient complexities for the expected gradient norm are of orders
\[
 D(1+m)\quad\text{and}\quad
 m+D+\frac{L_\sigma}{L}D(1+m^{1/q}).
\]
Suppose $D\ge1$.
Both expressions are at least $B(\eps)/2$ since $1\le D$ and $m\le Dm$.
If $m<1$ or $m\le(L_\sigma/L)m^{1/q}$, the first expression is at most $2B(\eps)$.
Otherwise, we have $1+m^{1/q}\le2m^{1/q}$ and the second expression is at most $2B(\eps)$.
Hence, \algref{alg:main} matches the better bound without knowing $L,\sigma,L_\sigma,p$ or $q$.

\paragraph{Bounded variance.}
For $p=q=2$, \thmref{thm:main} gives a gradient complexity of
\[
 \cO\left(1+\frac{L\Df+\sigma^2}{\eps^2}
 +\min\left\{\frac{L\Df\sigma^2}{\eps^4},
              \frac{L_\sigma\Df\sigma}{\eps^3}\right\}\right).
\]
When $L_\sigma=0$, the complexity reduces to $\cO(1+(L\Df+\sigma^2)/\eps^2)$.
In this case, the gradient difference is exact even though the stochastic gradients at the two points can both have nonzero variance.

\paragraph{Heavy-tailed noise.}
Suppose $L,\Df,\sigma,L_\sigma$ are fixed and positive.
As $\eps$ decreases to zero, $m$ increases to infinity.
Since $q\ge1$, the minimum in \eqn{eq:complex} is of order $m^{1/q}$.
Thus, the last two terms in \eqn{eq:complex} have orders $\eps^{-h}$ and $\eps^{-(2+h/q)}$, respectively, yielding a gradient complexity of
\begin{equation}\label{eq:power}
 \cO\big(\eps^{-\max\{h,\,2+h/q\}}\big).
\end{equation}
A larger $q$ improves this bound only until $2+h/q$ reaches $h$.
For example, when $p=4/3$ and $q=2$, both terms have order $\eps^{-4}$.
In this case, the quadratic example in \appref{app:scaling} shows that even estimating $\nabla f(x_0)$ to accuracy $\eps$ requires $\Omega(\eps^{-4})$ stochastic gradient evaluations.

\begin{table*}[t]
\caption{Gradient complexities for $p=3/2$ and fixed positive problem parameters. The second column lists the required problem parameters. $\widetilde{\cO}$ hides logarithmic factors.}
\label{tab:exponents}
\centering
\begin{tabular*}{\textwidth}{@{\extracolsep{\fill}}lcccc@{}}
\toprule
Method & Parameters & $q=1$ & $q=3/2$ & $q=2$\\
\midrule
\citet[Theorem~4.2]{fradin2026tight} & $L,\Df,p,q,\sigma,L_\sigma$ &  $\cO(\eps^{-5})$ & $\cO(\eps^{-4})$ & $\cO(\eps^{-7/2})$\\
\citet[Theorem~4.4]{fradin2026tight} & $L,\Df,L_\sigma$ & $\cO(\eps^{-6})$ & $\cO(\eps^{-6})$ & $\cO(\eps^{-6})$\\
\citet[\href{https://arxiv.org/pdf/2506.11214v2\#page=11}{Theorem~6}]{he2026complexity} & None &  -- & $\widetilde{\cO}(\eps^{-9/2})$ & $\widetilde{\cO}(\eps^{-9/2})$\\
\midrule
\algref{alg:main} & $\Df$ &  $\cO(\eps^{-5})$ & $\cO(\eps^{-4})$ & $\cO(\eps^{-7/2})$\\
\algref{alg:gap} & None &  $\cO(\eps^{-5})$ & $\cO(\eps^{-4})$ & $\cO(\eps^{-7/2})$\\
\bottomrule
\end{tabular*}
\end{table*}

Table~\ref{tab:exponents} compares the results for $p=3/2$.
For $q\ge p$, the triangle inequality and \eqn{eq:diff} imply
\[
 \big(\E_\xi[\|\nabla f(x;\xi)-\nabla f(y;\xi)\|^p]\big)^{1/p}
 \le\|\nabla f(x)-\nabla f(y)\|+\big(\E_\xi[\|z(x;\xi)-z(y;\xi)\|^q]\big)^{1/q}
 \le(L+L_\sigma)\|x-y\|.
\]
Hence, the method of \citet{he2026complexity} with recursive momentum achieves $\widetilde{\cO}(\eps^{-3p/(2(p-1))})$ without knowing $p$.
For $p=q=3/2$, their bound is $\widetilde{\cO}(\eps^{-9/2})$, while ours is $\cO(\eps^{-4})$.
By Jensen's inequality, our result also guarantees $\E[\gn{X_N}]\le\eps$.
For $q<p$, consider the example in Section~\ref{sec:assumptions} with $f=0$, $a=0$, $\E[w^q]<\infty$ and $\E[w^p]=\infty$.
By Fatou's lemma,
\[
 \liminf_{x\to0}\E\left[\left|\frac{\sin(wx)}{x}\right|^p\right]\ge\E[w^p]=\infty.
\]
Thus, the assumption of \citet{he2026complexity} on the gradient difference need not hold.

\paragraph{One gradient per sample.}
If each sample can be used at only one point, we can remove $v_{t,s}$ and $Z_t$ and normalize the initial weights over the remaining estimators.
Analyzing $u_{t,s}$ alone yields the following result.

\begin{corollary}\label{cor:plain}
Under Assumptions~\ref{as:obj} and~\ref{as:noise}, the above variant of \algref{alg:main} with $b=\Df$ ensures $\E[\gn{X_N}^2]\le\eps^2$ when
\[
 N\ge C_p(1+D)(1+m).
\]
\end{corollary}

\subsection{Key Steps in the Analysis}\label{sec:sketch}

\paragraph{Choice of the initial weights.}
By \lemref{lem:regret}, for any estimator $i$, we have
\begin{equation}\label{eq:regret-main}
 \sum_{t=1}^T\inner{Y_t}{d_{t,i}-d_t}
 \le \big(5+\log(1/\pi_i)\big)A_T.
\end{equation}
According to \eqn{eq:score-identity}, we can replace $Y_t$ on the left hand side by $\nabla f(x_t)$ after taking expectation.
For the right hand side, we only need to bound $\E[A_T]$, which satisfies
\[
 \E[A_T]\le \E\left[\sqrt{\sum_{t=1}^T\gn{x_t}^2}\right]
 +\sigma T^{1/p}.
\]
If we assign the same initial weight to all the estimators, the second term in the average comparison error is of order $\sigma T^{-1/h}\log\log T$.
This term can be larger than $\sigma s^{-1/h}$ for $s$ close to $T$.
Instead, by \eqn{eq:prior}, for $s=T/2^j$, we have
\[
 \frac{(5+\log(1/\pi_i))\sigma}{T^{1/h}}
 \le \frac{C(1+\log(1+j))}{2^{j/h}}\frac{\sigma}{s^{1/h}}
 \le \frac{C_p\sigma}{s^{1/h}}.
\]
Thus, the noise term is of the same order as the estimation error for a fixed $s$.
In \lemref{lem:score}, we use smoothness to control the remaining term involving $\gn{x_t}$.

\paragraph{From the first moment to the second moment.}
For normalized SGD, \citet[Theorem~6]{hubler2025gradient} give an example where the root mean square of the gradient norms along the trajectory decreases more slowly than their mean.
Thus, we need to be careful in selecting the output.
Fix the previous point $y$ and the estimate $H>0$ of its gradient norm, and let $G=\gn{x_\tau}$.
By comparing with the best choice of $s$ in \eqn{eq:rate}, we obtain
\begin{equation}\label{eq:candidate}
 \E[G]\le\frac{H}{8}
 +C_{p,q}\left(R_T(b)+\frac{R_T(b)^2}{H}\right).
\end{equation}
Averaging this bound over positive $H$ requires control of $1/H$, which may have infinite expectation.
By comparing $x_\tau$ with $y$, we only need to control $\min\{H,G\}$ up to the estimation errors.
By \eqn{eq:candidate},
\[
 \E[\min\{H,G\}^2]\le H\E[G]\le H^2/4+C_{p,q}R_T(b)^2.
\]
Hence, a first moment bound for $G$ suffices.
In \appref{app:upper}, we show that the errors in estimating the gradient norms can be controlled by $C_p\sigma T^{-1/h}$ in root mean square.
This gives a contraction by a factor of $1/2$ up to an additive term of order $R_T(b)$.
When $T$ doubles, $R_T(b)$ decreases by a factor of at most $\sqrt{2}$.
As $\sqrt{2}/2<1$, the errors from the previous stages form a geometric sum.

\section{Unknown Initial Function Gap}\label{sec:gap}

When $\Df$ is unknown, we fix a unit for the function value and try the following values of $b$ in order,
\begin{equation}\label{eq:guess}
 1,\ 2,\ 1/2,\ 4,\ 1/4,\ 8,\ 1/8,\ \ldots.
\end{equation}
We divide them into groups of size $1,2,4,8,\ldots$ and run \algref{alg:main} separately for each guess.
For a total budget of $M$ in one round, each guess in group $\ell$ of size $2^\ell$ receives
\begin{equation}\label{eq:share}
 n_\ell=\left\lfloor\frac{M}{16\cdot 2^\ell(\ell+1)^2}\right\rfloor
\end{equation}
gradient evaluations.
We skip the groups with $n_\ell<64$.

We compare the candidates in each group in pairs and retain the point with the smaller estimated gradient norm in each pair.
The batch sizes for successive comparisons are $n_\ell,2n_\ell,2n_\ell,4n_\ell,4n_\ell,\ldots$.
We then compare the group winners in decreasing order of $\ell$ and the final winner with $x_0$.
Starting from $M=1$, we double $M$ after each round and return the winner of the last completed round, denoted by $X_N$.
The details are given in \algref{alg:gap} in \appref{app:gap}.

\begin{theorem}\label{thm:gap}
Under Assumptions~\ref{as:obj}--\ref{as:diff}, let
\[
 S=1+|\log_2\Df|,\qquad \Gamma_{\Df}=S(1+\log S)^2.
\]
Given only $x_0$ and access to stochastic gradients, \algref{alg:gap} guarantees that for any fixed integer $N\ge1$,
\[
 \gradRMS{X_N}\le C_{p,q}R_{\max\{1,N/\Gamma_{\Df}\}}(\Df).
\]
In particular, $N\ge C_{p,q}\Gamma_{\Df}B(\eps)$ gradient evaluations suffice to ensure $\E[\gn{X_N}^2]\le\eps^2$.
\end{theorem}

The additional factor $\Gamma_{\Df}$ in \thmref{thm:gap} is independent of $\eps$.
To see why the dependence on the scale of $\Df$ is needed, we first consider the case where there are only $K$ possible values of $\Df$.

\begin{proposition}\label{prop:scale}
Suppose we are given $K$ positive numbers, one of which is $\Df$.
Under Assumptions~\ref{as:obj}--\ref{as:diff}, the variant of \algref{alg:gap} with one group in \appref{app:necessity} guarantees $\E[\gn{X_N}^2]\le\eps^2$ for any $N\ge C_{p,q}K B(\eps)$.

Conversely, let the $K$ numbers be any distinct integer powers of two.
For $1\le N\le K/32$ and any randomized algorithm using at most $N$ exact gradients, there exists a function $f:\R\to\R$ satisfying \asmref{as:obj} with $\Df$ in the given list and $L\Df=64$ such that
\[
 \pp\{|f'(X_N)|=1\}\ge3/4.
\]
The algorithm may know the list and $L\Df$, but neither $L$ nor $\Df$.
\end{proposition}

One may wonder whether taking a sufficiently large step can avoid trying several values of $\Df$.
In our construction, $f'(x)=-1$ except on a collection of short intervals.
We choose their locations at random so that, for any fixed $x$, the probability of observing a derivative different from $-1$ is at most $4/K$.
Fix the internal randomness of the algorithm and run it with the constant reply $-1$.
This gives at most $N+1$ fixed points, including the output.
By a union bound, with probability at least $1-4(N+1)/K$, all the queries and the output on the constructed function coincide with those in this run.
Thus, even if it can query points arbitrarily far away, it needs $\Omega(K)$ queries in the worst case.

For $\eps=1/2$ and $\sigma=0$, we have $B(\eps)=257$ in the lower bound.
Hence, the linear dependence on $K$ cannot be improved in general.
Taking the exponents to be $K,\ldots,2K-1$ gives $K+1\le S\le2K$.
Thus, a factor of order $S$ is necessary in the worst case in \thmref{thm:gap}.
Whether the remaining factor $(1+\log S)^2$ can be removed without a given list remains open.
The proofs are provided in \appref{app:gap}.

\section{Lower Bound}\label{sec:lower}

We now establish a matching lower bound for \thmref{thm:main}.
We allow the algorithm to choose any finite batch of points before drawing a fresh sample $\xi$.
At each point $x$ in the batch, the oracle returns both $f(x;\xi)$ and $\nabla f(x;\xi)$.
We count one gradient evaluation per point.

\begin{theorem}\label{thm:lower}
Let $p\in(1,2]$, $q\in[1,2]$, $L,\Df>0$ and $\sigma,L_\sigma\ge0$.
There exists a positive constant $c_{p,q}$ depending only on $p$ and $q$ such that the following holds for any $0<\eps\le\sqrt{L\Df}$.
In a sufficiently large dimension, for any randomized algorithm using at most $c_{p,q}B(\eps)$ gradient evaluations, there exists an instance of \eqn{eq:opt} satisfying Assumptions~\ref{as:obj}--\ref{as:diff} such that its output $X$ satisfies
\[
 \pp\{\gn{X}>4\eps/3\}\ge3/4.
\]
The algorithm may know all the problem parameters and return any point based on its observations.
\end{theorem}

\thmref{thm:lower} implies $\E[\gn{X}]>\eps$ and thus also gives a lower bound for the stronger criterion in \thmref{thm:main}.
Some restriction on $\eps$ is necessary since $\gn{x_0}\le\sqrt{2L\Df}$.
By taking $q=1$ and $L_\sigma=L$, we have $B(\eps)=(1+D)(1+m)$.
Thus, even with access to two gradients for each sample, we cannot improve the order in Corollary~\ref{cor:plain} on this class.

For $L_\sigma>0$ and $\eps\le c\sqrt{L\Df}$ with a small universal constant $c$, \citet[Theorem~3.2]{fradin2026tight} give a lower bound of the same order for zero-respecting algorithms.
These algorithms can only update coordinates revealed by previous gradients.
Their oracle also returns the exact value $f(x)$.
In \thmref{thm:lower}, we allow arbitrary query points but only give the sample value $f(x;\xi)$ along with the stochastic gradient.
\citet{arjevani2023lower} study general randomized algorithms and gradients of sample functions under second moment assumptions.
We extend this construction to the case of different moment orders and separate bounds on the smoothness of the objective function and the gradient noise.

We briefly explain how the last term in \eqn{eq:complex} arises.
Following \citet{carmon2020lower} and \citet{arjevani2023lower}, we construct a function in which a new coordinate becomes useful only when the preceding one is sufficiently large.
We hide each coordinate at a random position in a separate block.
Unless the algorithm guesses the position of a hidden coordinate, each new sample reveals at most one more coordinate, with probability $\cO(1/m)$ for large $m$.
By canceling the corresponding term in the sample function, we hide this coordinate in both the function value and its gradient.
For $L_\sigma>0$, the smoothness and noise difference assumptions lead to a distance scale proportional to
\[
 \max\left\{\frac{\eps}{L},
       \frac{\eps}{L_\sigma}m^{1-1/q}\right\}.
\]
Dividing $\Df$ by the product of $\eps$ and this distance gives the length of the sequence up to rounding and constants.
Multiplying the length by $m$ gives the last term in \eqn{eq:complex}.
The complete proof, including the cases of a short sequence and $L_\sigma=0$, is provided in \appref{app:lower}.

\section{Conclusion}\label{sec:conclusion}

In this paper, we propose an adaptive variance reduction method for stochastic non-convex optimization under heavy-tailed noise.
Our method compares different momentum estimators along the same sequence of iterates using only two stochastic gradients per update.
Given a bound on the initial function gap, it achieves the optimal gradient complexity without knowing the smoothness and noise parameters.

\bibliographystyle{abbrvnat}
\bibliography{references}

@article{arjevani2023lower,
  author  = {Arjevani, Yossi and Carmon, Yair and Duchi, John C. and Foster, Dylan J. and Srebro, Nathan and Woodworth, Blake},
  title   = {Lower Bounds for Non-Convex Stochastic Optimization},
  journal = {Mathematical Programming},
  volume  = {199},
  number  = {1--2},
  pages   = {165--214},
  year    = {2023}
}

@article{carmon2020lower,
  author  = {Carmon, Yair and Duchi, John C. and Hinder, Oliver and Sidford, Aaron},
  title   = {Lower Bounds for Finding Stationary Points {I}},
  journal = {Mathematical Programming},
  volume  = {184},
  number  = {1--2},
  pages   = {71--120},
  year    = {2020}
}

@article{cesa2007improved,
  author  = {Cesa-Bianchi, Nicol{\`o} and Mansour, Yishay and Stoltz, Gilles},
  title   = {Improved Second-Order Bounds for Prediction with Expert Advice},
  journal = {Machine Learning},
  volume  = {66},
  number  = {2--3},
  pages   = {321--352},
  year    = {2007}
}

@inproceedings{cutkosky2019momentum,
  author    = {Cutkosky, Ashok and Orabona, Francesco},
  title     = {Momentum-Based Variance Reduction in Non-Convex {SGD}},
  booktitle = {Advances in Neural Information Processing Systems 32},
  pages     = {15236--15245},
  year      = {2019}
}

@inproceedings{fang2018spider,
  author    = {Fang, Cong and Li, Chris Junchi and Lin, Zhouchen and Zhang, Tong},
  title     = {{SPIDER}: Near-Optimal Non-Convex Optimization via Stochastic Path-Integrated Differential Estimator},
  booktitle = {Advances in Neural Information Processing Systems 31},
  pages     = {687--697},
  year      = {2018}
}

@inproceedings{fradin2026tight,
  author    = {Fradin, Adrien and Sadiev, Abdurakhmon and Condat, Laurent and Richt{\'a}rik, Peter},
  title     = {Tight Lower Bounds and Optimal Algorithms for Stochastic Nonconvex Optimization with Heavy-Tailed Noise},
  booktitle = {Proceedings of the 29th International Conference on Artificial Intelligence and Statistics},
  pages     = {2548--2556},
  year      = {2026},
  eprint    = {2512.18713v2},
  archivePrefix = {arXiv}
}

@article{ghadimi2013stochastic,
  author  = {Ghadimi, Saeed and Lan, Guanghui},
  title   = {Stochastic First- and Zeroth-Order Methods for Nonconvex Stochastic Programming},
  journal = {SIAM Journal on Optimization},
  volume  = {23},
  number  = {4},
  pages   = {2341--2368},
  year    = {2013}
}

@article{he2026complexity,
  author  = {He, Chuan and Lu, Zhaosong and Sun, Defeng and Deng, Zhanwang},
  title   = {Complexity of Normalized Stochastic First-Order Methods with Momentum Under Heavy-Tailed Noise},
  journal = {Mathematics of Operations Research},
  year    = {2026},
  eprint  = {2506.11214v2},
  archivePrefix = {arXiv}
}

@article{hsu2016loss,
  author  = {Hsu, Daniel and Sabato, Sivan},
  title   = {Loss Minimization and Parameter Estimation with Heavy Tails},
  journal = {Journal of Machine Learning Research},
  volume  = {17},
  number  = {18},
  pages   = {1--40},
  year    = {2016}
}

@inproceedings{hubler2025gradient,
  author    = {H{\"u}bler, Florian and Fatkhullin, Ilyas and He, Niao},
  title     = {From Gradient Clipping to Normalization for Heavy Tailed {SGD}},
  booktitle = {Proceedings of the 28th International Conference on Artificial Intelligence and Statistics},
  pages     = {2413--2421},
  year      = {2025}
}

@inproceedings{li2021page,
  author    = {Li, Zhize and Bao, Hongyan and Zhang, Xiangliang and Richt{\'a}rik, Peter},
  title     = {{PAGE}: A Simple and Optimal Probabilistic Gradient Estimator for Nonconvex Optimization},
  booktitle = {Proceedings of the 38th International Conference on Machine Learning},
  pages     = {6286--6295},
  year      = {2021}
}

@article{orabona2018scale,
  author  = {Orabona, Francesco and P{\'a}l, D{\'a}vid},
  title   = {Scale-Free Online Learning},
  journal = {Theoretical Computer Science},
  volume  = {716},
  pages   = {50--69},
  year    = {2018}
}

\clearpage
\appendix
\allowdisplaybreaks[2]
\numberwithin{equation}{section}

\section{Proof of \thmref{thm:main} and Corollary~\ref{cor:plain}}\label{app:upper}

We first give a moment inequality and use it to bound the estimation errors of \eqn{eq:u} and \eqn{eq:v}.
Then, we analyze the weighting strategy in \eqn{eq:weights} and the decrease of the objective function.
Finally, we prove the convergence guarantee for the point selected at the end of each stage.

\subsection{A Moment Inequality}\label{app:moment}

\begin{lemma}\label{lem:moment}
Suppose that $\delta_1,\ldots,\delta_n$ are random vectors.
For each $i$, $\delta_i$ has zero mean given $\delta_1,\ldots,\delta_{i-1}$.
Then, for any $r\in[1,2]$, we have
\begin{equation}\label{eq:moment}
 \E\left[\norm{\sum_{i=1}^n \delta_i}^{r}\right]
 \le 2^r \sum_{i=1}^n \E[\|\delta_i\|^r].
\end{equation}
\end{lemma}

\begin{proof}
For $r=1$, the result follows directly from the triangle inequality.
For $1<r\le2$, let $x$ be a fixed vector and $\delta$ be a random vector with zero mean.
Let $\delta'$ be an independent copy of $\delta$.
By Jensen's inequality and the symmetry of $\delta-\delta'$, we have
\begin{align*}
 \E[\|x+\delta\|^r]
 &=\E_\delta\left[\norm{\E_{\delta'}[x+\delta-\delta']}^r\right]\\
 &\le \E[\|x+\delta-\delta'\|^r]\\
 &=\frac12\E\big[\|x+\delta-\delta'\|^r+\|x-\delta+\delta'\|^r\big]\\
 &\le \E\left[\left(\frac{\|x+\delta-\delta'\|^2+\|x-\delta+\delta'\|^2}{2}\right)^{r/2}\right]\\
 &=\E\left[(\|x\|^2+\|\delta-\delta'\|^2)^{r/2}\right]\\
 &\le \|x\|^r+\E[\|\delta-\delta'\|^r]\\
 &\le \|x\|^r+2^{r-1}\E[\|\delta\|^r+\|\delta'\|^r]\\
 &=\|x\|^r+2^r\E[\|\delta\|^r].
\end{align*}
The second and third inequalities follow from the concavity and subadditivity of $u^{r/2}$ on $[0,\infty)$, respectively.
Fixing $\delta_1,\ldots,\delta_{i-1}$, we can apply the above inequality with $x=\sum_{k=1}^{i-1}\delta_k$ and $\delta=\delta_i$.
Taking expectation over the previous observations gives
\[
 \E\left[\norm{\sum_{k=1}^i\delta_k}^r\right]
 \le \E\left[\norm{\sum_{k=1}^{i-1}\delta_k}^r\right]+2^r\E[\|\delta_i\|^r].
\]
Summing over $i=1,\ldots,n$ completes the proof.
\end{proof}

\subsection{Estimation Errors of Momentum and Variance Reduction}\label{app:track}

In this subsection and the next two subsections, we fix the history before the updates of one stage, including the value of $H>0$.
Thus, $\eta$ is a fixed finite number.
Since $\|d_t\|\le1$ and $x_1=x_0$, we have
\[
 \|x_t-x_0\|\le(t-1)\eta,\qquad
 \gn{x_t}\le\gn{x_0}+L(t-1)\eta.
\]
In particular, all the true gradient norms in this stage are bounded for fixed $H$.
We take expectation over $H$ only after analyzing the output selection.

\begin{lemma}\label{lem:tracking}
Under Assumptions~\ref{as:obj}--\ref{as:diff}, for $1\le t\le T$ and each $s$ in \eqn{eq:scales}, we have
\begin{align}
 \E[\|u_{t+1,s}-\nabla f(x_{t+1})\|]
 &\le \frac{2\sigma}{\min\{t,s\}^{1/h}}+L\eta s,\label{eq:track-plain}\\
 \E[\|v_{t+1,s}-\nabla f(x_{t+1})\|]
 &\le \frac{2\sigma}{\min\{t,s\}^{1/h}}+2L_\sigma\eta s^{1/q}.\label{eq:track-vr}
\end{align}
\end{lemma}

\begin{proof}
Fix $s$ and denote $\beta_{t,s}$ by $\beta_t$.
For $1\le k\le t$, let
\[
 a_{k,t}=\prod_{j=k+1}^t(1-\beta_j),\qquad
 \omega_{k,t}=\beta_k a_{k,t},
\]
where an empty product is $1$.
By expanding \eqn{eq:u} and \eqn{eq:v}, we obtain
\begin{align}
 u_{t+1,s}&=\sum_{k=1}^t\omega_{k,t}Y_k,\label{eq:u-expand}\\
 v_{t+1,s}&=\sum_{k=1}^t\omega_{k,t}Y_k+\sum_{k=1}^t a_{k,t}Z_k.\label{eq:v-expand}
\end{align}
We first give several properties of the coefficients.
Since $\beta_1=1$, setting $a_{0,t}=0$ gives
\begin{align}
 \omega_{k,t}&=a_{k,t}-a_{k-1,t},\qquad
 \sum_{k=1}^j\omega_{k,t}=a_{j,t},\qquad
 \sum_{k=1}^t\omega_{k,t}=1.\label{eq:telescope}
\end{align}
If $t\le s$, then
\[
 \omega_{k,t}=\frac{1}{k}\prod_{j=k+1}^t\frac{j-1}{j}=\frac1t.
\]
If $t>s$, then
\[
 \omega_{k,t}=
 \begin{cases}
 s^{-1}(1-1/s)^{t-s},& k\le s,\\
 s^{-1}(1-1/s)^{t-k},& k>s.
 \end{cases}
\]
Here a zeroth power is $1$, including the case $s=1$.
Combining the two cases, we have
\begin{align}
 \sum_{k=1}^t\omega_{k,t}^p
 &\le \bigg(\max_{1\le k\le t}\omega_{k,t}\bigg)^{p-1}\sum_{k=1}^t\omega_{k,t}
 \le \min\{t,s\}^{1-p}.\label{eq:omegap}
\end{align}
Moreover, since $0\le a_{k,t}\le1$ and $\beta_k\ge1/s$, we obtain
\begin{equation}\label{eq:aq}
 \sum_{k=1}^t a_{k,t}^q
 \le\sum_{k=1}^t a_{k,t}
 =\sum_{k=1}^t\frac{\omega_{k,t}}{\beta_k}
 \le s\sum_{k=1}^t\omega_{k,t}=s.
\end{equation}

Next, let $g_k=\nabla f(x_k)$ and write the two noise terms as
\[
 Y_k-g_k=z(x_k;\xi_k),\qquad
 Z_k-(g_{k+1}-g_k)=z(x_{k+1};\xi_k)-z(x_k;\xi_k).
\]
Both $x_k$ and $x_{k+1}$ are determined before drawing $\xi_k$.
Hence, each noise term has zero mean given the previous observations.
The two terms use the same $\xi_k$ and can be dependent.
We apply \lemref{lem:moment} to their sums separately.

For the first term, by Jensen's inequality, \lemref{lem:moment}, \asmref{as:noise} and \eqn{eq:omegap}, we have
\begin{align}
 \E\left[\norm{\sum_{k=1}^t\omega_{k,t}(Y_k-g_k)}\right]
 &\le\left(\E\left[\norm{\sum_{k=1}^t\omega_{k,t}(Y_k-g_k)}^p\right]\right)^{1/p}\notag\\
 &\le2\left(\sum_{k=1}^t\omega_{k,t}^p\E[\|Y_k-g_k\|^p]\right)^{1/p}\notag\\
 &\le2\sigma\left(\min\{t,s\}^{1-p}\right)^{1/p}
 =\frac{2\sigma}{\min\{t,s\}^{1/h}}.\label{eq:noise-p}
\end{align}
For the second term, by \asmref{as:diff} and \eqn{eq:update}, we have
\[
 \E[\|Z_k-(g_{k+1}-g_k)\|^q]
 \le L_\sigma^q\E[\|x_{k+1}-x_k\|^q]
 =L_\sigma^q\eta^q\E[\|d_k\|^q]\le L_\sigma^q\eta^q.
\]
Then, by \lemref{lem:moment} and \eqn{eq:aq}, we obtain
\begin{align}
 \E\left[\norm{\sum_{k=1}^t a_{k,t}\big(Z_k-(g_{k+1}-g_k)\big)}\right]
 &\le2\left(\sum_{k=1}^t a_{k,t}^q\E[\|Z_k-(g_{k+1}-g_k)\|^q]\right)^{1/q}\notag\\
 &\le2L_\sigma\eta\left(\sum_{k=1}^t a_{k,t}^q\right)^{1/q}
 \le 2L_\sigma\eta s^{1/q}.\label{eq:noise-q}
\end{align}
For $q=1$, the triangle inequality directly gives the upper bound $L_\sigma\eta\sum_{k=1}^t a_{k,t}\le L_\sigma\eta s$.

Finally, it follows from \eqn{eq:telescope} that
\begin{align}
 g_{t+1}-\sum_{k=1}^t\omega_{k,t}g_k
 &=\sum_{k=1}^t\omega_{k,t}(g_{t+1}-g_k)\notag\\
 &=\sum_{k=1}^t\omega_{k,t}\sum_{j=k}^t(g_{j+1}-g_j)\notag\\
 &=\sum_{j=1}^t\bigg(\sum_{k=1}^j\omega_{k,t}\bigg)(g_{j+1}-g_j)
 =\sum_{j=1}^t a_{j,t}(g_{j+1}-g_j).\label{eq:cancel}
\end{align}
Combining \eqn{eq:u-expand}, \eqn{eq:noise-p} and \eqn{eq:cancel}, we have
\begin{align*}
 \E[\|u_{t+1,s}-g_{t+1}\|]
 &\le \E\left[\norm{\sum_{k=1}^t\omega_{k,t}(Y_k-g_k)}\right]
       +\sum_{k=1}^t a_{k,t}\E[\|g_{k+1}-g_k\|]\\
 &\le \frac{2\sigma}{\min\{t,s\}^{1/h}}+L\eta\sum_{k=1}^t a_{k,t}\\
 &\le \frac{2\sigma}{\min\{t,s\}^{1/h}}+L\eta s.
\end{align*}
For the variance reduction estimator, substituting \eqn{eq:cancel} into \eqn{eq:v-expand} gives
\[
 v_{t+1,s}-g_{t+1}
 =\sum_{k=1}^t\omega_{k,t}(Y_k-g_k)+\sum_{k=1}^t a_{k,t}\big(Z_k-(g_{k+1}-g_k)\big).
\]
Applying the triangle inequality, \eqn{eq:noise-p} and \eqn{eq:noise-q} completes the proof.
\end{proof}

\subsection{Analysis of the Weighting Strategy}\label{app:weights}

\begin{lemma}\label{lem:regret}
For any sequence $Y_1,\ldots,Y_T$ and directions satisfying $\|d_{t,i}\|\le1$, the weights in \eqn{eq:prior} and \eqn{eq:weights} guarantee that, for every $i$,
\[
 \sum_{t=1}^T\inner{Y_t}{d_{t,i}-d_t}
 \le \big(5+\log(1/\pi_i)\big)\sqrt{\sum_{t=1}^T\|Y_t\|^2}.
\]
\end{lemma}

\begin{proof}
We use a potential function to analyze the exponential weights.
For $a>0$ and a vector $r$ with entries $r_i$, let
\[
 \Phi_a(r)=a\log\left(\sum_i\pi_i\exp(r_i/a)\right),\qquad
 \Phi_0(r)=\max_i r_i.
\]
For $a\ge b>0$, by the concavity of $u^{b/a}$, we have
\[
 \Phi_a(r)
 =a\log\left(\sum_i\pi_i\big(\exp(r_i/b)\big)^{b/a}\right)
 \le a\log\left(\left(\sum_i\pi_i\exp(r_i/b)\right)^{b/a}\right)
 =\Phi_b(r).
\]
The same inequality holds for $b=0$, since $\sum_i\pi_i\exp(r_i/a)\le\exp(\max_i r_i/a)$.

Let $r_t$ be the vector with entries $r_{t,i}$ and denote the score of direction $i$ by $l_{t,i}=\inner{Y_t}{d_{t,i}}$.
Then $r_t=r_{t-1}+l_t$ and $|l_{t,i}|\le\|Y_t\|$.
As $A_t\ge A_{t-1}$, we have
\begin{equation}\label{eq:phi-increase}
 \Phi_{A_t}(r_t)-\Phi_{A_{t-1}}(r_{t-1})
 \le\Phi_{A_{t-1}}(r_{t-1}+l_t)-\Phi_{A_{t-1}}(r_{t-1}).
\end{equation}
We bound the right hand side by considering the following two cases.

\noindent\textbf{Case 1.} $0<\|Y_t\|\le A_{t-1}$.
For $0\le u\le1$, let
\[
 F(u)=\Phi_{A_{t-1}}(r_{t-1}+u l_t),\qquad
 P_i(u)=\frac{\pi_i\exp((r_{t-1,i}+u l_{t,i})/A_{t-1})}
 {\sum_j\pi_j\exp((r_{t-1,j}+u l_{t,j})/A_{t-1})}.
\]
Taking the first and second derivatives, we obtain
\begin{align*}
 F'(u)&=\sum_i P_i(u)l_{t,i},\\
 P_i'(u)&=\frac{P_i(u)}{A_{t-1}}\left(l_{t,i}-\sum_j P_j(u)l_{t,j}\right),\\
 F''(u)&=\frac{1}{A_{t-1}}
 \left(\sum_i P_i(u)l_{t,i}^2-\left(\sum_i P_i(u)l_{t,i}\right)^2\right)
 \le\frac{\|Y_t\|^2}{A_{t-1}}.
\end{align*}
Note that $P_i(0)=w_{t,i}$.
By Taylor's theorem and $A_t\le\sqrt{2}A_{t-1}$,
\begin{align*}
 F(1)-F(0)
 &=F'(0)+\int_0^1(1-u)F''(u)\,du\\
 &\le\sum_i w_{t,i}l_{t,i}+\frac{\|Y_t\|^2}{2A_{t-1}}\\
 &=\inner{Y_t}{d_t}+\frac{A_t+A_{t-1}}{2A_{t-1}}(A_t-A_{t-1})\\
 &\le\inner{Y_t}{d_t}+\frac{\sqrt{2}+1}{2}(A_t-A_{t-1}).
\end{align*}

\noindent\textbf{Case 2.} $\|Y_t\|>A_{t-1}$.
In this case, $A_{t-1}$ can be zero.
Since $l_{t,i}\le\|Y_t\|$ for every $i$, for $a>0$ we have
\[
 \Phi_a(r_t)
 \le a\log\left(\exp(\|Y_t\|/a)\sum_i\pi_i\exp(r_{t-1,i}/a)\right)
 =\|Y_t\|+\Phi_a(r_{t-1}).
\]
For $a=0$, the same bound follows by taking the maximum over $i$.
Since $\inner{Y_t}{d_t}\ge-\|Y_t\|$, we have
\begin{align*}
 \Phi_{A_{t-1}}(r_t)-\Phi_{A_{t-1}}(r_{t-1})-\inner{Y_t}{d_t}
 &\le2\|Y_t\|\\
 &=2\frac{A_t+A_{t-1}}{\|Y_t\|}(A_t-A_{t-1})\\
 &\le2(\sqrt{2}+1)(A_t-A_{t-1})\\
 &\le5(A_t-A_{t-1}).
\end{align*}
When $\|Y_t\|=0$, both the scores and $A_t$ remain unchanged.
Combining the two cases with \eqn{eq:phi-increase} and summing over $t$, we obtain
\[
 \Phi_{A_T}(r_T)
 \le\Phi_0(0)+\sum_{t=1}^T\inner{Y_t}{d_t}+5(A_T-A_0)
 =\sum_{t=1}^T\inner{Y_t}{d_t}+5A_T.
\]
On the other hand, for $A_T>0$ and any $i$,
\[
 \Phi_{A_T}(r_T)\ge A_T\log\big(\pi_i\exp(r_{T,i}/A_T)\big)
 =\sum_{t=1}^T\inner{Y_t}{d_{t,i}}-A_T\log(1/\pi_i).
\]
Combining the above two inequalities gives the desired result.
If $A_T=0$, all the scores are zero and the result holds directly.
\end{proof}

\begin{lemma}\label{lem:score}
Under Assumptions~\ref{as:obj} and~\ref{as:noise}, suppose $b\ge\Df$.
Let $\bar g=T^{-1}\sum_{t=1}^T\gn{x_t}$.
For either estimator with $s=T/2^j$, we have
\begin{equation}\label{eq:expected-score}
 \frac{5+\log(1/\pi_i)}{T}\E[A_T]
 \le\frac12\E[\bar g]+C\left(\sqrt{\frac{Lb}{T}}+L\eta\right)+\frac{C_p\sigma}{s^{1/h}}.
\end{equation}
\end{lemma}

\begin{proof}
For simplicity, let $\lambda_i=5+\log(1/\pi_i)$.
By \eqn{eq:prior}, we have
\begin{equation}\label{eq:weight-size}
 \sum_{k=0}^{\log_2T}\frac{1}{(1+k)^2}
 \le 1+\int_1^\infty u^{-2}\,du=2,\qquad
 \lambda_i\le5+\log4+2\log(1+j).
\end{equation}
Since $2^j\le T$ and $1/h>0$, it follows that
\begin{equation}\label{eq:two-bounds}
 \frac{\lambda_i^2}{\sqrt T}\le\frac{(5+\log4+2\log(1+j))^2}{2^{j/2}}\le C,\qquad
 \frac{\lambda_i}{T^{1/h}}\le\frac{5+\log4+2\log(1+j)}{2^{j/h}s^{1/h}}\le\frac{C_p}{s^{1/h}}.
\end{equation}
Both constants are finite since an exponential function grows faster than any polynomial in $j$.

Recall $g_t=\nabla f(x_t)$.
Applying the triangle inequality to the concatenated vectors, we obtain
\begin{align}
 \E[A_T]
 &\le \E\left[\sqrt{\sum_{t=1}^T\|g_t\|^2}\right]
      +\E\left[\sqrt{\sum_{t=1}^T\|Y_t-g_t\|^2}\right]\notag\\
 &\le \E\left[\sqrt{\sum_{t=1}^T\|g_t\|^2}\right]
      +\E\left[\left(\sum_{t=1}^T\|Y_t-g_t\|^p\right)^{1/p}\right]\notag\\
 &\le \E\left[\sqrt{\sum_{t=1}^T\|g_t\|^2}\right]
      +\left(\sum_{t=1}^T\E[\|Y_t-g_t\|^p]\right)^{1/p}\notag\\
 &\le \E\left[\sqrt{\sum_{t=1}^T\|g_t\|^2}\right]+\sigma T^{1/p},\label{eq:A}
\end{align}
where the second inequality follows from $p\le2$ and the third one follows from Jensen's inequality.
By \eqn{eq:two-bounds}, the last term satisfies
\begin{equation}\label{eq:A-noise}
 \frac{\lambda_i}{T}\sigma T^{1/p}=\frac{\lambda_i\sigma}{T^{1/h}}\le\frac{C_p\sigma}{s^{1/h}}.
\end{equation}

It remains to bound the first term in \eqn{eq:A}.
By smoothness, for any $x$, we have
\begin{align}
 f_*&\le f\left(x-\frac{\nabla f(x)}{L}\right)
 \le f(x)-\frac{\gn{x}^2}{L}+\frac{L}{2}\frac{\gn{x}^2}{L^2}
 = f(x)-\frac{\gn{x}^2}{2L}.\label{eq:selfbound}
\end{align}
Moreover, by \eqn{eq:update},
\[
 f(x_{t+1})\le f(x_t)-\eta\inner{g_t}{d_t}+\frac{L\eta^2}{2}\|d_t\|^2
 \le f(x_t)+\eta\|g_t\|+\frac{L\eta^2}{2}.
\]
Since $x_1=x_0$, for all $1\le t\le T$,
\[
 f(x_t)-f_*
 \le b+\eta\sum_{k=1}^{t-1}\|g_k\|+\frac{(t-1)L\eta^2}{2}
 \le b+\eta T\bar g+\frac{TL\eta^2}{2}.
\]
Let $M_g=\max_{1\le t\le T}\|g_t\|$.
Combining the above inequality with \eqn{eq:selfbound} gives
\[
 M_g^2\le 2Lb+2L\eta T\bar g+L^2\eta^2T,\qquad
 M_g\le\sqrt{2Lb}+\sqrt{2L\eta T\bar g}+L\eta\sqrt T.
\]
We can now use the first inequality in \eqn{eq:two-bounds} to obtain
\begin{align}
 \frac{\lambda_i}{T}\sqrt{\sum_{t=1}^T\|g_t\|^2}
 &\le\frac{\lambda_i}{T}\sqrt{M_g\sum_{t=1}^T\|g_t\|}
 =\lambda_i\sqrt{\frac{M_g\bar g}{T}}\notag\\
 &\le \frac{\bar g}{4}+\frac{\lambda_i^2}{T}M_g\notag\\
 &\le \frac{\bar g}{4}+\frac{\lambda_i^2}{\sqrt T}
 \left(\sqrt{\frac{2Lb}{T}}+\sqrt{2L\eta\bar g}+L\eta\right)\notag\\
 &\le \frac{\bar g}{4}+C\sqrt{\frac{Lb}{T}}+C\sqrt{L\eta\bar g}+CL\eta\notag\\
 &\le \frac{\bar g}{2}+C\left(\sqrt{\frac{Lb}{T}}+L\eta\right).\label{eq:A-true}
\end{align}
The second and last inequalities use $\sqrt{uv}\le u/4+v$ for $u,v\ge0$.
Taking expectation in \eqn{eq:A-true} and substituting it and \eqn{eq:A-noise} into \eqn{eq:A} completes the proof.
\end{proof}

\subsection{Convergence Analysis within One Stage}\label{app:descent}

\begin{lemma}\label{lem:descent}
Under the conditions of \thmref{thm:main}, suppose $H>0$.
For any $s$ in \eqn{eq:scales}, the updates in \algref{alg:main} satisfy
\begin{align}
 \frac{1}{T}\sum_{t=1}^T\E[\gn{x_t}]
 &\le\frac{2b}{\eta T}
 +C_{p,q}\left(\sqrt{\frac{Lb}{T}}+\frac{\sigma}{s^{1/h}}
   +\eta\big(L+\min\{Ls,L_\sigma s^{1/q}\}\big)\right).
 \label{eq:single-length}
\end{align}
Consequently, for $\eta$ in \eqn{eq:eta} and an independent uniform index $\tau$ in $\{1,\ldots,T\}$,
\[
 \E[\gn{x_\tau}]\le \frac{H}{8}
       +C_{p,q}\left(R_T(b)+\frac{R_T(b)^2}{H}\right).
\]
\end{lemma}

\begin{proof}
By the smoothness of $f$ and the update rule in \eqn{eq:update}, we have
\[
 f(x_{t+1})\le f(x_t)-\eta\inner{g_t}{d_t}+\frac{L\eta^2}{2}\|d_t\|^2
 \le f(x_t)-\eta\inner{g_t}{d_t}+\frac{L\eta^2}{2}.
\]
Rearranging the terms and summing over $t$, we obtain
\begin{equation}\label{eq:decrease}
 \frac1T\sum_{t=1}^T\inner{g_t}{d_t}
 \le\frac{f(x_1)-f(x_{T+1})}{\eta T}+\frac{L\eta}{2}
 \le\frac{b}{\eta T}+\frac{L\eta}{2}.
\end{equation}
Since $d_{t,i}$ and $d_t$ are computed before drawing $\xi_t$, for any fixed $i$,
\begin{align}
 \frac1T\sum_{t=1}^T\E[\inner{g_t}{d_{t,i}}]
 &=\frac1T\sum_{t=1}^T\E[\inner{g_t}{d_t}]
   +\frac1T\sum_{t=1}^T\E[\inner{Y_t}{d_{t,i}-d_t}]\notag\\
 &\le\frac{b}{\eta T}+\frac{L\eta}{2}+\frac{5+\log(1/\pi_i)}{T}\E[A_T]\notag\\
 &\le\frac{b}{\eta T}+\frac12\E[\bar g]
    +C\left(\sqrt{\frac{Lb}{T}}+L\eta\right)+\frac{C_p\sigma}{s^{1/h}},\label{eq:score-upper}
\end{align}
where the first inequality follows from \eqn{eq:decrease} and \lemref{lem:regret}, and the second follows from \lemref{lem:score}.

Next, we give a lower bound on the left hand side of \eqn{eq:score-upper}.
Let $a$ be any vector and $d=a/\|a\|$ if $a\ne0$, and $d=0$ otherwise.
For any vector $g$,
\begin{align}
 \inner{g}{d}
 &=\inner{a}{d}+\inner{g-a}{d}
 \ge\|a\|-\|g-a\|
 \ge\|g\|-2\|g-a\|.\label{eq:normalization}
\end{align}
At $t=1$, all directions are zero.
For $t\ge2$, applying \eqn{eq:normalization} to $u_{t,s}$ and using \eqn{eq:track-plain}, we have
\[
 \E[\inner{g_t}{d_{t,i}}]
 \ge\E[\|g_t\|]-2\E[\|g_t-u_{t,s}\|]
 \ge\E[\|g_t\|]-\frac{4\sigma}{\min\{t-1,s\}^{1/h}}-2L\eta s.
\]
For the direction of $v_{t,s}$, by \eqn{eq:track-vr}, we similarly obtain
\[
 \E[\inner{g_t}{d_{t,i}}]
 \ge\E[\|g_t\|]-\frac{4\sigma}{\min\{t-1,s\}^{1/h}}-4L_\sigma\eta s^{1/q}.
\]
We bound the sum of the noise terms using $h\ge2$ and $s\le T$,
\begin{align}
 \sum_{t=2}^T\frac{1}{\min\{t-1,s\}^{1/h}}
 &\le\sum_{k=1}^s k^{-1/h}+(T-s)s^{-1/h}\notag\\
 &\le\int_0^s u^{-1/h}\,du+(T-s)s^{-1/h}\notag\\
 &=\frac{h}{h-1}s^{1-1/h}+(T-s)s^{-1/h}
 \le 2Ts^{-1/h}.\label{eq:warmup}
\end{align}
For each $s$, the bound in \eqn{eq:score-upper} applies to both directions.
Thus, we can use the better of the two lower bounds, which gives
\begin{align}
 \E[\bar g]-\frac{\|g_1\|}{T}-\frac{8\sigma}{s^{1/h}}
 -4\eta\min\{Ls,L_\sigma s^{1/q}\}
 &\le \frac{b}{\eta T}+\frac12\E[\bar g]
    +C\left(\sqrt{\frac{Lb}{T}}+L\eta\right)+\frac{C_p\sigma}{s^{1/h}}.
 \label{eq:combine-stage}
\end{align}
The term $\|g_1\|/T$ accounts for the first iteration.
By \eqn{eq:selfbound} and $x_1=x_0$,
\[
 \frac{\|g_1\|}{T}\le\frac{\sqrt{2Lb}}{T}\le\sqrt{\frac{2Lb}{T}}.
\]
Moving $\E[\bar g]/2$ to the left hand side of \eqn{eq:combine-stage} and multiplying both sides by $2$ proves \eqn{eq:single-length}.

Let $s_*$ be a minimizer of \eqn{eq:rate} for $N=T$.
Choose $s$ to be the largest power of two no greater than $s_*$.
Since $T$ is a power of two and $1\le s_*\le T$, this $s$ is included in \eqn{eq:scales} and $s_*/2<s\le s_*$.
It follows that
\begin{align*}
 \sqrt{\frac{Lb}{T}}&\le R_T(b),\\
 \frac{\sigma}{s^{1/h}}&\le 2^{1/h}\frac{\sigma}{s_*^{1/h}}\le\sqrt{2}R_T(b),\\
 \eta\big(L+\min\{Ls,L_\sigma s^{1/q}\}\big)
 &\le\frac{16}{H}\frac{b}{T}\big(L+\min\{Ls_*,L_\sigma s_*^{1/q}\}\big)
 \le\frac{16R_T(b)^2}{H}.
\end{align*}
Substituting these bounds and $2b/(\eta T)=H/8$ into \eqn{eq:single-length}, we have
\[
 \E[\gn{x_\tau}]
 =\frac1T\sum_{t=1}^T\E[\gn{x_t}]
 \le \frac{H}{8}+C_{p,q}\left(R_T(b)+\frac{R_T(b)^2}{H}\right).
\]
This completes the proof.
\end{proof}

\subsection{Estimation of the Gradient Norm}\label{app:validation}

For a scalar random variable $U$, we denote its root mean square by $\|U\|_{L^2}=(\E[U^2])^{1/2}$.
We first show that the error of the gradient norm estimation has a bounded second moment under \asmref{as:noise}.

\begin{lemma}\label{lem:robust}
Under \asmref{as:noise}, for any $n\ge5$ and any point $x$ chosen before drawing the $n$ samples, we have
\begin{equation}\label{eq:estimate}
 \big\|\hatg_n(x)-\gn{x}\big\|_{L^2}\le C_p\sigma n^{-1/h}.
\end{equation}
\end{lemma}

\begin{proof}
Fix $x$ and let $k=\lfloor n/5\rfloor$.
Recall the group averages $a_1,\ldots,a_5$ in \eqn{eq:median}.
By \lemref{lem:moment} and \asmref{as:noise}, for each group $i$,
\[
 \E[\|a_i-\nabla f(x)\|^p]
 =\frac1{k^p}\E\left[\norm{\sum_{j=1}^k z(x;\xi_{i,j})}^p\right]
 \le\frac{2^p}{k^p}\sum_{j=1}^k\E[\|z(x;\xi_{i,j})\|^p]
 \le\frac{2^p\sigma^p}{k^{p-1}}.
\]
Markov's inequality implies that for any $t>0$,
\[
 \pp\{\|a_i-\nabla f(x)\|>t\}\le\left(\frac{2\sigma}{k^{1/h}t}\right)^p.
\]

By the reverse triangle inequality, for every $i$,
\[
 \big|\|a_i\|-\gn{x}\big|\le\|a_i-\nabla f(x)\|.
\]
If at least three of the five averages satisfy $\|a_i-\nabla f(x)\|\le t$, the median in \eqn{eq:median} lies in $[\gn{x}-t,\gn{x}+t]$.
Consequently, an estimation error larger than $t$ requires at least three groups to have errors larger than $t$.
By independence of the groups and the union bound, for any $t>0$,
\begin{align}
 \pp\left\{\big|\hatg_n(x)-\gn{x}\big|>t\right\}
 &\le\min\left\{1,\binom53\left(\frac{2\sigma}{k^{1/h}t}\right)^{3p}\right\}.\label{eq:tail}
\end{align}

If $\sigma=0$, the estimation is exact.
Otherwise, setting $u_0=2\sigma/k^{1/h}$ and integrating \eqn{eq:tail}, we obtain
\begin{align*}
 \E\left[\big|\hatg_n(x)-\gn{x}\big|^2\right]
 &=\int_0^\infty 2u\,\pp\left\{\big|\hatg_n(x)-\gn{x}\big|>u\right\}\,du\\
 &\le\int_0^{u_0}2u\,du+2\binom53 u_0^{3p}\int_{u_0}^\infty u^{1-3p}\,du\\
 &=\left(1+\frac{2\binom53}{3p-2}\right)u_0^2
 \le C_p\sigma^2 n^{-2/h},
\end{align*}
where the last inequality follows from $k\ge n/10$.
Since the bound is independent of $x$, it also holds after taking expectation over a random $x$.
\end{proof}

\subsection{Convergence of the Reported Points}\label{app:report}

\begin{lemma}\label{lem:contract}
Let $y$ and $y'$ be the points retained before and after a stage of $T$ iterations, respectively.
Under the conditions of \thmref{thm:main}, we have
\begin{equation}\label{eq:contract}
 \gradRMS{y'}
 \le \frac12\gradRMS{y}+C_{p,q}R_T(b).
\end{equation}
\end{lemma}

\begin{proof}
Let $Q=\gn{y}$ and $G=\gn{x_\tau}$.
Denote the two estimation errors by
\[
 E_0=|H-Q|,\qquad E_1=|\hatg_T(x_\tau)-G|.
\]
If $H=0$, set $G=Q$ and $E_1=0$.
We first show that
\begin{equation}\label{eq:select}
 \gn{y'}\le\min\{Q,H,G\}+E_0+E_1.
\end{equation}
For $H=0$, this holds since $y'=y$ and $E_0=Q$.
For $H>0$, there are two cases.
\begin{itemize}
 \item If we retain $y$, then $H\le\hatg_T(x_\tau)$ and
 \[
  \gn{y'}=Q\le H+E_0\le\hatg_T(x_\tau)+E_0\le G+E_0+E_1.
 \]
 \item If $x_\tau$ is selected, then $\hatg_T(x_\tau)<H$ and
 \[
  \gn{y'}=G\le\hatg_T(x_\tau)+E_1<H+E_1\le Q+E_0+E_1.
 \]
\end{itemize}
Thus \eqn{eq:select} holds for every outcome, even though the candidate depends on $H$ through the learning rate.
Here we use $\min\{Q,H,G\}\le\min\{H,G\}$.
In \appref{app:gap}, we will use the bound by $\min\{Q,G\}$ when comparing two candidates.

For fixed $y$ and $H>0$, it follows from \lemref{lem:descent} that
\begin{align*}
 \E[\min\{H,G\}^2]
 &\le H\E[G]\le H\left[\frac{H}{8}+C_{p,q}\left(R_T(b)+\frac{R_T(b)^2}{H}\right)\right]\\
 &=\frac{H^2}{8}+C_{p,q}H R_T(b)+C_{p,q}R_T(b)^2\\
 &\le\frac{H^2}{4}+\big(2C_{p,q}^2+C_{p,q}\big)R_T(b)^2.
\end{align*}
Here we use $uv\le u^2/8+2v^2$ in the last step.
For $H=0$, the left hand side is zero.
Taking expectation over $y$ and $H$, we thus obtain
\begin{align}
 \|\min\{H,G\}\|_{L^2}
 &\le\left(\frac14\E[H^2]+C_{p,q}R_T(b)^2\right)^{1/2}\notag\\
 &\le\frac12\|H\|_{L^2}+C_{p,q}R_T(b)\notag\\
 &\le\frac12\|Q\|_{L^2}+\frac12\|E_0\|_{L^2}+C_{p,q}R_T(b).\label{eq:capped}
\end{align}
By \lemref{lem:robust}, each of the two estimation errors satisfies
\[
 \|E_i\|_{L^2}\le C_p\sigma T^{-1/h}\le C_p R_T(b),\quad i=0,1,
\]
where the last inequality follows from $s\le T$ in \eqn{eq:rate}.
The bound for $E_1$ holds by first fixing $x_\tau$ and then drawing the samples used for its estimation.
Combining \eqn{eq:select} and \eqn{eq:capped} gives
\begin{align*}
 \gradRMS{y'}
 &\le\|\min\{H,G\}\|_{L^2}+\sum_{i=0}^1\|E_i\|_{L^2}\\
 &\le\frac12\|Q\|_{L^2}+\frac32\|E_0\|_{L^2}+\|E_1\|_{L^2}+C_{p,q}R_T(b)\\
 &\le\frac12\|Q\|_{L^2}+C_{p,q}R_T(b).
\end{align*}
In particular, this proof does not require $\E[G^2]$ or $\E[1/H]$ to be finite.
\end{proof}

\begin{proof}[Proof of \thmref{thm:main}]
We first show that for any $1\le M\le N$,
\begin{equation}\label{eq:rate-scale}
 R_M(b)\le\sqrt{N/M}\,R_N(b).
\end{equation}
Let $s_*$ minimize \eqn{eq:rate} for $N$.
For $M$ we choose $s=\min\{M,s_*\}$.
Since $s_*\le N$ and $1/h\le1/2$, we have
\begin{align*}
 \frac{\sigma}{s^{1/h}}
 &=\left(\frac{s_*}{s}\right)^{1/h}\frac{\sigma}{s_*^{1/h}}
 \le\sqrt{\frac NM}\frac{\sigma}{s_*^{1/h}},\\
 \sqrt{\frac{b}{M}\big(L+\min\{Ls,L_\sigma s^{1/q}\}\big)}
 &\le \sqrt{\frac NM}
 \sqrt{\frac{b}{N}\big(L+\min\{Ls_*,L_\sigma s_*^{1/q}\}\big)}.
\end{align*}
Adding the above two inequalities proves \eqn{eq:rate-scale}.

Let $T_j=16\cdot2^j$ for $j=0,1,\ldots$, and denote the point retained after stage $j$ by $y_j$.
Set $y_{-1}=x_0$.
The initial gradient norm is finite by \eqn{eq:selfbound}.
Hence, \lemref{lem:contract} implies by induction that the gradient norm at every reported point has a finite second moment.
Suppose stage $J$ is the last completed stage.
Applying \lemref{lem:contract} repeatedly gives
\begin{align}
 \gradRMS{y_J}
 &\le\frac{\gn{x_0}}{2^{J+1}}
     +C_{p,q}\sum_{j=0}^J\frac{R_{T_j}(b)}{2^{J-j}}\notag\\
 &\le\frac{\sqrt{2Lb}}{2^{J+1}}
     +C_{p,q}R_{T_J}(b)\sum_{j=0}^J\frac{2^{(J-j)/2}}{2^{J-j}}\notag\\
 &\le C_{p,q}R_{T_J}(b).\label{eq:last-stage}
\end{align}
In the second inequality, we use \eqn{eq:selfbound} and \eqn{eq:rate-scale}.
In the last inequality, we use
\[
 \frac{\sqrt{2Lb}}{2^{J+1}}\le 2\sqrt{2}\sqrt{\frac{Lb}{T_J}}\le 2\sqrt{2}R_{T_J}(b),
 \qquad
 \sum_{k=0}^J 2^{-k/2}\le\frac{1}{1-2^{-1/2}}.
\]
As each stage reserves $4T_j$ gradient evaluations, $J$ is determined by $N$ and
\[
 4T_J\le N<4\sum_{j=0}^{J+1}T_j<16T_J.
\]
It follows from \eqn{eq:last-stage} and \eqn{eq:rate-scale} that
\[
 \gradRMS{X_N}\le C_{p,q}R_{T_J}(b)
 \le C_{p,q}\sqrt{N/T_J}\,R_N(b)\le C_{p,q}R_N(b).
\]
If no stage has been completed, $N<64$ and
$\gn{X_N}=\gn{x_0}\le\sqrt{2Lb}\le12R_N(b)$.
This proves \eqn{eq:main} for all $N\ge1$.

It remains to derive the gradient complexity.
First, suppose $N\ge B(\eps)$ and take $s=\max\{1,m\}$.
Then $1\le s\le N$ and $\sigma s^{-1/h}\le\eps$.
For $m\ge1$, we have
\[
 \frac{\Df}{N}\big(L+\min\{Ls,L_\sigma s^{1/q}\}\big)
 =\frac{\eps^2}{N}\left(D+D\min\left\{m,\frac{L_\sigma}{L}m^{1/q}\right\}\right)
 \le\eps^2.
\]
For $0\le m<1$, we use $s=1$ and bound the same term by $2L\Df/N\le2\eps^2$.
Thus $R_N(\Df)\le(1+\sqrt{2})\eps$ in either case.
Let $C_0\ge1$ be the constant in \eqn{eq:main} and take $a=(1+\sqrt{2})C_0$.
Replacing $\eps$ by $\eps/a$ multiplies $D$ by $a^2$ and $m$ by $a^h$.
Since $a^{h/q}\le a^h$, we obtain
\[
 B(\eps/a)\le a^{2+h}B(\eps).
\]
Consequently, for $N\ge a^{2+h}B(\eps)$, \eqn{eq:main} yields
\[
 \gradRMS{X_N}\le C_0R_N(\Df)\le (1+\sqrt{2})C_0\frac{\eps}{a}=\eps.
\]
This completes the proof.
\end{proof}

\begin{proof}[Proof of Corollary~\ref{cor:plain}]
If only $u_{t,s}$ is maintained, we use $\pi_i=(1+j)^{-2}/\sum_{k=0}^{\log_2T}(1+k)^{-2}$.
This only increases $\pi_i$ for the remaining estimators.
Thus, \eqn{eq:two-bounds} still holds.
In \lemref{lem:descent}, we use \eqn{eq:track-plain} alone, which replaces $\min\{Ls,L_\sigma s^{1/q}\}$ by $Ls$ in \eqn{eq:single-length}.
All the subsequent steps hold with
\[
 R_N(b)=\min_{1\le s\le N}\left\{\frac{\sigma}{s^{1/h}}+\sqrt{\frac{Lb(1+s)}{N}}\right\}.
\]
The same stage schedule is valid since the number of gradient evaluations only decreases.
Taking $s=\max\{1,m\}$, for $N\ge(1+D)(1+m)$, we have
\[
 \frac{\sigma}{s^{1/h}}\le\eps,\qquad
 \frac{L\Df(1+s)}{N}\le\frac{2\eps^2D(1+m)}{N}\le2\eps^2.
\]
Rescaling $\eps$ as in the proof of \thmref{thm:main} gives the result.
\end{proof}

\section{Proofs for the Unknown Initial Function Gap}\label{app:gap}

\subsection{The Algorithm and Its Gradient Complexity}\label{app:group-alg}

In \algref{alg:gap}, each comparison uses fresh samples for both points.
We keep the first point in case of a tie.

\begin{algorithm}[ht]
\caption{Adaptive Variance Reduction with Unknown Initial Function Gap}\label{alg:gap}
\begin{algorithmic}[1]
\STATE \textbf{Input} Initial point $x_0$
\STATE Let $b_1,b_2,b_3,\ldots$ be $1,2,1/2,4,1/4,8,1/8,\ldots$, respectively
\STATE For each call to $\hatg_n(x)$, draw $n$ fresh stochastic gradients at $x$ and form five groups of size $\lfloor n/5\rfloor$
\STATE Set $\hatg_n(x)=\operatorname{median}\{\|a_1\|,\ldots,\|a_5\|\}$, where $a_1,\ldots,a_5$ are the group averages
\STATE Define $\operatorname{Compare}_n(x,y)$ to return $x$ if $\hatg_n(x)\le\hatg_n(y)$ and $y$ otherwise
\FOR{$M=1,2,4,8,\ldots$}
  \STATE Set $n_\ell=\lfloor M/(16\cdot2^\ell(\ell+1)^2)\rfloor$ for $\ell=0,1,\ldots$ until $n_\ell<64$
  \IF{$n_0<64$}
     \STATE Set $y=x_0$
  \ELSE
     \STATE Let $J$ be the largest index with $n_J\ge64$
     \FOR{$\ell=J,J-1,\ldots,0$}
        \FOR{$i=2^\ell,\ldots,2^{\ell+1}-1$}
           \STATE Run \algref{alg:main} from $x_0$ with $b=b_i$ for $n_\ell$ gradient evaluations and save its output
        \ENDFOR
        \FOR{$k=1,\ldots,\ell$}
           \STATE Set $n=n_\ell 2^{\lfloor k/2\rfloor}$ and pair the remaining points in order
           \STATE Replace each pair $(x,x')$ by $\operatorname{Compare}_n(x,x')$
        \ENDFOR
        \STATE Denote the remaining point of group $\ell$ by $y_\ell$
        \STATE Set $y=y_\ell$ if $\ell=J$ and $y=\operatorname{Compare}_{n_\ell}(y,y_\ell)$ otherwise
     \ENDFOR
     \STATE Set $y=\operatorname{Compare}_{n_0}(x_0,y)$
  \ENDIF
  \STATE Report $y$ after the $M$ reserved gradient evaluations
\ENDFOR
\end{algorithmic}
\end{algorithm}

If $n_0<64$, no gradient evaluation is needed.
We now count the gradient evaluations in a round with $n_0\ge64$.
For group $\ell$, running \algref{alg:main} costs at most $2^\ell n_\ell$ evaluations.
At the $k$th step of the comparisons within group $\ell$, there are $2^{\ell-k+1}$ points, each using $n_\ell 2^{\lfloor k/2\rfloor}$ fresh gradient evaluations.
Hence, the number of evaluations used by these comparisons is at most
\[
 \sum_{k=1}^\ell 2^{\ell-k+1}n_\ell 2^{\lfloor k/2\rfloor}
 =2^{\ell+1}n_\ell\sum_{k=1}^\ell 2^{-\lceil k/2\rceil}
 \le 2^{\ell+1}n_\ell\cdot 2\sum_{k=1}^\infty 2^{-k}
 =4\cdot2^\ell n_\ell.
\]
Comparing $y_\ell$ with the current point requires at most $2n_\ell$ evaluations.
Including the last comparison with $x_0$, the total number in the round is at most
\[
 \sum_{\ell=0}^J(2^\ell n_\ell+4\cdot2^\ell n_\ell+2n_\ell)+2n_0
 \le7\sum_{\ell=0}^J 2^\ell n_\ell+2n_0
 \le\frac{7M}{16}\sum_{\ell=0}^\infty\frac{1}{(\ell+1)^2}+\frac{2M}{16}
 \le M.
\]
Here we use $\sum_{\ell=0}^\infty(\ell+1)^{-2}\le 1+\int_1^\infty t^{-2}\,dt=2$.
As in \algref{alg:main}, unused evaluations are left idle.
We return the last reported point $X_N$ at any fixed budget $N$.

\subsection{Proof of \thmref{thm:gap}}\label{app:group-result}

We will use the following direct consequence of \eqn{eq:select} and \lemref{lem:robust}.
If a comparison of two points with batch size $n$ returns a point $x'$, then for \emph{either} input point $x$,
\begin{equation}\label{eq:compare-l2}
 \gradRMS{x'}\le\gradRMS{x}+2C_p\sigma n^{-1/h}.
\end{equation}
Indeed, apply the comparison in \eqn{eq:select} with $Q,G$ being the two true gradient norms and $H$ being the estimate of $Q$.
The same two cases apply, including $H=0$, since a tie is broken in favor of the first point.
The minimum is bounded by $\gn{x}$ and both estimation errors have root mean square at most $C_p\sigma n^{-1/h}$.
In particular, we need no bound on the gradient norm at the other point.
This is important since some guesses in \eqn{eq:guess} may be smaller than the initial function gap.

\begin{proof}[Proof of \thmref{thm:gap}]
Let $M$ be the budget of the last completed round.
Since $\sum_{j=0}^{\log_2 M}2^j=2M-1$ and the next round has budget $2M$, we have
\begin{equation}\label{eq:round}
 2M-1\le N<4M-1.
\end{equation}
Let $r=\lceil\log_2\Df\rceil$.
Then $b_*=2^r$ satisfies $\Df\le b_*<2\Df$.
Its index in \eqn{eq:guess} is $2r$ for $r\ge1$, and $1-2r$ for $r\le0$.
In either case, this index is at most $2S$.
Denote the group containing $b_*$ by $\ell_*$.
It follows that
\begin{equation}\label{eq:group}
 2^{\ell_*}\le2S,\qquad
 \ell_*+1\le 2+\log_2 S\le 2(1+\log S),\qquad
 2^{\ell_*}(\ell_*+1)^2\le8S(1+\log S)^2=8\Gamma_{\Df}.
\end{equation}

Let $v=\max\{1,N/\Gamma_{\Df}\}$.
We consider two cases according to whether group $\ell_*$ is used in this round.

\noindent\textbf{Case 1.} $n_{\ell_*}\ge64$.
Let $x_*$ denote the point returned by \algref{alg:main} for $b_*$.
By \thmref{thm:main} and the definition of $R_N(b)$,
\[
 \gradRMS{x_*}\le C_{p,q}R_{n_{\ell_*}}(b_*)
 \le\sqrt{2}C_{p,q}R_{n_{\ell_*}}(\Df).
\]
In the first comparison involving $x_*$, we apply \eqn{eq:compare-l2} with $x=x_*$.
In the next comparison, we apply it with $x$ being the winner of the first comparison, regardless of which point won.
Repeating this argument until only $y_{\ell_*}$ remains gives
\begin{align}
 \gradRMS{y_{\ell_*}}
 &\le\gradRMS{x_*}
   +2C_p\sigma\sum_{k=1}^{\ell_*}(n_{\ell_*}2^{\lfloor k/2\rfloor})^{-1/h}\notag\\
 &\le\gradRMS{x_*}
   +4C_p\sigma n_{\ell_*}^{-1/h}\sum_{k=0}^\infty 2^{-k/h}\notag\\
 &\le C_{p,q}R_{n_{\ell_*}}(\Df),\label{eq:groupwinner}
\end{align}
where we use $\sigma n_{\ell_*}^{-1/h}\le R_{n_{\ell_*}}(\Df)$ and $1/h>0$.

Next, we start from the comparison involving $y_{\ell_*}$ and the winner of the preceding groups.
If $\ell_*=J$, $y_{\ell_*}$ itself is the starting point.
By \eqn{eq:share}, $n_{\ell-1}\ge2n_\ell$ for every $\ell\ge1$.
Thus, applying \eqn{eq:compare-l2} to the subsequent comparisons, including the one with $x_0$, gives
\begin{align*}
 \gradRMS{X_N}
 &\le\gradRMS{y_{\ell_*}}
   +2C_p\sigma\left(\sum_{\ell=0}^{\ell_*}n_\ell^{-1/h}+n_0^{-1/h}\right)\\
 &\le\gradRMS{y_{\ell_*}}
   +2C_p\sigma n_{\ell_*}^{-1/h}\left(\sum_{\ell=0}^{\ell_*}2^{-(\ell_*-\ell)/h}+1\right)\\
 &\le C_{p,q}R_{n_{\ell_*}}(\Df).
\end{align*}

It remains to bound $n_{\ell_*}$.
Since $\lfloor u\rfloor\ge u/2$ for $u\ge1$, by \eqn{eq:share}, \eqn{eq:group} and \eqn{eq:round},
\begin{equation}\label{eq:budgetgood}
 n_{\ell_*}\ge \frac{M}{32\cdot2^{\ell_*}(\ell_*+1)^2}
 \ge \frac{M}{256\Gamma_{\Df}}\ge\frac{N}{1024\Gamma_{\Df}}.
\end{equation}
Thus $v\le1024n_{\ell_*}$.
Since $R_N(b)$ is nonincreasing in $N$, it follows from \eqn{eq:rate-scale} that
\[
 R_{n_{\ell_*}}(\Df)\le\max\{1,\sqrt{v/n_{\ell_*}}\}\,R_v(\Df)
 \le32R_v(\Df).
\]

\noindent\textbf{Case 2.} $n_{\ell_*}<64$.
In this case, by \eqn{eq:share}, \eqn{eq:group} and \eqn{eq:round},
\[
 N<4M<4\cdot64\cdot16\cdot 2^{\ell_*}(\ell_*+1)^2\le 32768\Gamma_{\Df}.
\]
If no group is used, the output is $x_0$.
Otherwise, the last comparison is with $x_0$.
By \eqn{eq:compare-l2} and \eqn{eq:selfbound}, in both cases,
\begin{align*}
 \gradRMS{X_N}
 &\le \gn{x_0}+2C_p\sigma
 \le\sqrt{2L\Df}+2C_p\sigma\\
 &\le C_p\left(\sqrt{\frac{L\Df}{v}}+\frac{\sigma}{v^{1/h}}\right)
 \le C_p R_v(\Df),
\end{align*}
where we use $1\le v\le32768$.
This proves the desired bound for any fixed $N$.
Finally, applying the last part of the proof of \thmref{thm:main} with budget $v$ gives the stated gradient complexity.
\end{proof}

\subsection{Proof of Proposition~\ref{prop:scale}}\label{app:necessity}

\begin{proof}
\noindent\textbf{Upper bound.}
Round $K$ up to the nearest power of two $K'$, so $K\le K'<2K$.
Repeat the first guess $K'-K$ times and put all the $K'$ guesses in one group.
For each round with budget $M=1,2,4,\ldots$, set
\[
 n=\left\lfloor\frac{M}{5K'}\right\rfloor.
\]
If $n<64$, report $x_0$.
Otherwise, run \algref{alg:main} for each guess with budget $n$ and use the comparisons within a group in \algref{alg:gap}, replacing $n_\ell$ by $n$.
Report the winner after the round.
By the counting argument in Section~\ref{app:group-alg}, the total cost is at most $K'n+4K'n\le M$.

Let $M$ be the budget of the last completed round.
By \eqn{eq:round}, $M>N/4$.
Thus, if $N\ge2560K$, then $M/(5K')\ge64$ and
\[
 n\ge\frac{M}{10K'}\ge\frac{N}{80K}.
\]
At least one of the guesses is $\Df$.
Applying \eqn{eq:groupwinner} to this guess gives
\[
 \gradRMS{X_N}\le C_{p,q}R_n(\Df).
\]
By the last part of the proof of \thmref{thm:main}, the right hand side is at most $\eps$ for $N\ge C_{p,q}KB(\eps)$ with a sufficiently large $C_{p,q}$.

\noindent\textbf{Lower bound.}
The main idea is to construct a family of functions whose derivatives are equal to $-1$ except on short intervals.
The increase on these intervals makes each function lower bounded.
Their locations depend on the scale of the function.

\noindent\textbf{Construction.}
Set $x_0=0$.
Write the given list as $\{2^i:i\in\mathcal I\}$, where $\mathcal I$ is a set of $K$ distinct integers.
Choose $i$ uniformly from $\mathcal I$ and $u$ uniformly from $[1/4,3/4]$, independently.
For a fixed choice of $i,u$, let
\[
 R=2^{i-1},\qquad \Df=2R=2^i,\qquad L=32/R.
\]
On $(-\infty,R]$, we set $f'(x)=-1$.
For $k=0,1,\ldots$, let
\begin{align*}
 I_k&=[2^kR,2^{k+1}R],\qquad
 c_k=(1+u)2^kR,\qquad w_k=2^{k/2}R/4,\\
 f'(x)&=-1+L\max\{w_k-|x-c_k|,0\},\quad x\in I_k.
\end{align*}
Finally, define $f(x)=\int_0^x f'(t)\,dt$.

Since $w_k\le 2^kR/4$ and $c_k$ belongs to the middle half of $I_k$, the interval $[c_k-w_k,c_k+w_k]$ is contained in $I_k$.
In particular, $f'$ equals $-1$ at both endpoints of $I_k$.
Thus, $f'$ is continuous and piecewise linear with slopes $0,L,-L$, implying that $f$ is $L$-smooth.

We next verify the initial function gap.
On each $I_k$, the integral of $f'+1$ is the area of a triangle with base $2w_k$ and height $Lw_k$.
In particular,
\[
 \int_{I_k}(f'(t)+1)\,dt=Lw_k^2=\frac{32}{R}\cdot\frac{2^k R^2}{16}=2^{k+1}R.
\]
For $x\le R$, we have $f(x)=-x\ge-R$.
For $x\in I_k$, using the areas of the preceding triangles gives
\[
 f(x)=-x+\sum_{j=0}^{k-1}2^{j+1}R+\int_{2^kR}^x(f'(t)+1)\,dt
 \ge-2^{k+1}R+2(2^k-1)R=-2R.
\]
Since $f(0)=0$ and $f(R)=-R$, we obtain
\[
 \Df/2=R\le f(0)-\inf_x f(x)\le 2R=\Df,\qquad L\Df=64.
\]

\noindent\textbf{Probability of observing a derivative different from $-1$.}
Fix a point $x$ independently of $i,u$.
For $x<R$, the derivative always equals $-1$.
For $x\in[2^kR,2^{k+1}R)$, fixing $i$ and taking probability over $u$ gives
\[
 \pp_u\{f'(x)\ne-1\}
 =\pp_u\{|x-c_k|<w_k\}
 \le\frac{2w_k}{2^kR/2}=2^{-k/2}.
\]
Here we use the fact that $c_k$ is uniform on an interval of length $2^kR/2$.
For any fixed $x>0$, different values of $i$ with $R\le x$ give different indices $k=\lfloor\log_2 x\rfloor-i+1$.
Hence, for every fixed $x\in\R$,
\begin{align}
 \pp_{i,u}\{f'(x)\ne-1\}
 &=\frac1K\sum_{i\in\mathcal I}\pp_u\{f'(x)\ne-1\}
 \le\frac1K\sum_{k=0}^{\infty}2^{-k/2}
 <\frac4K.\label{eq:rare-interval}
\end{align}

\noindent\textbf{Adaptive queries.}
Give the algorithm the entire list and the product $L\Df=64$.
Fix its internal randomness and run it with the constant reply $-1$.
Its queries and output are now at most $N+1$ fixed points, independent of $i,u$.
By \eqn{eq:rare-interval} and the union bound, the probability that the derivative differs from $-1$ at any of these points is at most
\[
 \frac{4(N+1)}{K}\le\frac{8N}{K}\le\frac14.
\]
Otherwise, the actual first reply is $-1$.
By induction, all subsequent queries, replies and the output are the same as in the run with constant replies.
Thus $f'(X_N)=-1$ with probability at least $3/4$.
Taking expectation over the internal randomness and then fixing a choice of $i,u$ proves the proposition.
\end{proof}

\section{Proof of \thmref{thm:lower}}\label{app:lower}

We consider the oracle in Section~\ref{sec:lower}, which gives at least as much information as the one in Section~\ref{sec:assumptions}.
The algorithm can use all previous replies and its own randomness to select the next batch.
It may output a point it has never queried.
We set $x_0=0$.

We first construct a function of $K$ variables.
To obtain a small gradient, the algorithm has to make progress in all the $K$ coordinates.
Subtracting a second function hides the next coordinate in both the function value and the gradient.
The construction follows the chain of \citet{carmon2020lower} and the sample function construction in Section~5.1 of \citet{arjevani2023lower}.
We give the details since we need to bound two different moments of the noise, and the smoothness of the mean function is specified separately.

\subsection{Construction of the Two Functions}\label{app:functions}

Let $u(t)=\min\{1,\max\{0,2t-1\}\}$ and define
\begin{equation}\label{eq:gates}
 \psi(t)=10u(t)^3-15u(t)^4+6u(t)^5,\qquad
 \phi(t)=\frac{\pi}{2}+\arctan t .
\end{equation}
For $z\in\R^K$, set $z_0=1$ and define
\begin{align}
 F_i(z)&=\psi(-z_{i-1})\phi(-z_i)-\psi(z_{i-1})\phi(z_i),
 & F(z)&=\sum_{i=1}^K F_i(z).\label{eq:chain}
\end{align}
Here $z$ is a variable in $\R^K$, distinct from the gradient noise $z(x;\xi)$.
To define the perturbation of $F$, let $(a)_+=\max\{a,0\}$ and set
\begin{align}
 U_i(z)&=\sum_{j=i}^K(8|z_j|-1)_+^3,\qquad
 \chi_i(z)=(1-U_i(z))_+^3,\qquad
 W(z)=\sum_{i=1}^K F_i(z)\chi_i(z).\label{eq:mask}
\end{align}
In particular, $\chi_i(z)=1$ if $|z_j|\le1/8$ for all $j\ge i$, and $\chi_i(z)=0$ if $|z_j|\ge1/4$ for some $j\ge i$.

To see the role of $W$, consider $K=2$, $z_1\ge1$ and $|z_2|\le1/8$.
In this case, $\chi_1=0$, $\chi_2=1$ and
\[
 F(z)=-\phi(z_1)-\phi(z_2),\qquad W(z)=-\phi(z_2).
\]
Thus, $F-W=-\phi(z_1)$ and its gradient give no information about the second coordinate.
We can use $F-W$ on one outcome of a random sample and add a suitable multiple of $W$ on the other to ensure unbiasedness.

\begin{lemma}\label{lem:chain}
The functions $F$ and $W$ are twice continuously differentiable.
For any $z\in\R^K$, the following properties hold.
\begin{enumerate}
 \item $|F(z)|\le\pi K$, $\|\nabla F(z)\|\le28\sqrt K$ and $\|\nabla^2 F(z)\|_{\op}\le400$, where $\|\cdot\|_{\op}$ denotes the operator norm.
 \item If $j$ is the first index for which $|z_j|<1$, then $\partial_j F(z)\le-1/2$.
 \item $\|\nabla W(z)\|\le241$ and $\|\nabla^2 W(z)\|_{\op}\le17000$, independently of $K$.
 \item Suppose $0\le r<K$ and $|z_j|\le1/8$ for all $j>r$.
 The values and gradients of $F$ and $W$ depend only on $z_1,\ldots,z_{r+1}$.
 The value and gradient of $F-W$ depend only on $z_1,\ldots,z_r$.
 In both cases the gradient vanishes in the remaining coordinates.
\end{enumerate}
\end{lemma}

\begin{proof}
We verify the four properties in order.

\noindent\textbf{1. Bounds on the derivatives of $F$.}
The function $\psi$ is zero on $(-\infty,1/2]$ and one on $[1,\infty)$.
For $1/2<t<1$, writing $u=2t-1$ gives
\[
 \psi'(t)=60u^2(1-u)^2,\qquad
 \psi''(t)=240u(1-u)(1-2u).
\]
Both derivatives vanish at the endpoints by continuity.
It follows that
\[
 0\le\psi\le1,\qquad 0\le\psi'\le4,\qquad |\psi''|\le60.
\]
Similarly,
\[
 0<\phi(t)<\pi,\qquad
 0<\phi'(t)=\frac{1}{1+t^2}\le1,\qquad
 |\phi''(t)|=\frac{2|t|}{(1+t^2)^2}\le1.
\]
At most one of $\psi(-z_{i-1})$ and $\psi(z_{i-1})$ is nonzero, and the same holds for their derivatives.
Therefore,
\[
 |F_i(z)|\le\pi,\qquad
 \|\nabla F_i(z)\|\le4\pi+1\le14.
\]
The absolute values of the entries of the Hessian of $F_i$ on coordinates $i-1,i$ are bounded by the corresponding entries of
\[
 \begin{pmatrix}
 60\pi&4\\
 4&1
 \end{pmatrix}.
\]
For $i=1$, only the last coordinate of this two dimensional expression is used.
The maximum absolute row sum is at most $200$, and hence $\|\nabla^2 F_i(z)\|_{\op}\le200$.
Since each variable occurs in at most two consecutive terms,
\[
 |F(z)|\le\sum_{i=1}^K|F_i(z)|\le\pi K,\qquad
 \|\nabla F(z)\|^2=\sum_{i=1}^K|\partial_i F(z)|^2\le 28^2 K.
\]
For any $v\in\R^K$, taking $v_0=0$, we further obtain
\[
 |v^\top\nabla^2 F(z)v|
 \le\sum_{i=1}^K|v^\top\nabla^2 F_i(z)v|
 \le200\sum_{i=1}^K(v_{i-1}^2+v_i^2)\le400\|v\|^2.
\]
This proves the first property.

\noindent\textbf{2. A large partial derivative.}
By the choice of $j$, $|z_{j-1}|\ge1$, including the case $j=1$.
Hence, $\psi(-z_{j-1})+\psi(z_{j-1})=1$.
Using $|z_j|<1$ gives
\begin{align*}
 \partial_j F_j(z)
 &=-\psi(-z_{j-1})\phi'(-z_j)-\psi(z_{j-1})\phi'(z_j)
 =-\frac{1}{1+z_j^2}\le-\frac12.
\end{align*}
If $j<K$, the only other term involving $z_j$ satisfies
\[
 \partial_j F_{j+1}(z)
 =-\psi'(-z_j)\phi(-z_{j+1})-\psi'(z_j)\phi(z_{j+1})\le0.
\]
Adding the two terms gives $\partial_j F(z)\le-1/2$.

\noindent\textbf{3. Bounds on the derivatives of $W$.}
The function $t\mapsto(8|t|-1)_+^3$ is constant around zero and has continuous first and second derivatives at $|t|=1/8$.
Also, the first two derivatives of $(1-u)_+^3$ vanish at $u=1$.
Thus, $W$ is twice continuously differentiable.

Consider a term $F_i\chi_i$ in \eqn{eq:mask}.
If $|z_{i-1}|\le1/2$, then $F_i$ and its first two derivatives are zero.
If $U_i\ge1$, the same holds for $\chi_i$.
Consequently, this term or one of its first two derivatives can be nonzero only if
\begin{equation}\label{eq:only-one}
 |z_{i-1}|>1/2,\qquad |z_j|<1/4\quad\text{for all }j\ge i.
\end{equation}
At most one index satisfies \eqn{eq:only-one}.
Indeed, if $i<k$ were two such indices, the first would imply $|z_{k-1}|<1/4$ and the second would require $|z_{k-1}|>1/2$.

For $U_i<1$, let $a_j=(8|z_j|-1)_+$ for $j\ge i$.
Then $0\le a_j<1$ and $\sum_{j=i}^K a_j^3<1$.
Since $U_i$ is a sum of functions of individual coordinates, its Hessian is diagonal and
\[
 \|\nabla U_i\|^2=24^2\sum_{j=i}^K a_j^4\le24^2\sum_{j=i}^K a_j^3\le24^2,\qquad
 \|\nabla^2 U_i\|_{\op}=384\max_{j\ge i}a_j\le384.
\]
Differentiating $\chi_i$ gives
\[
 \nabla\chi_i=-3(1-U_i)^2\nabla U_i,\qquad
 \nabla^2\chi_i=6(1-U_i)\nabla U_i\nabla U_i^\top-3(1-U_i)^2\nabla^2 U_i.
\]
Therefore, $\|\nabla\chi_i\|\le72$ and $\|\nabla^2\chi_i\|_{\op}\le6\cdot24^2+3\cdot384=4608$.
Applying the product rule to the only possible nonzero term, we have
\begin{align*}
 \|\nabla W\|
 &\le\chi_i\|\nabla F_i\|+|F_i|\|\nabla\chi_i\|\le14+72\pi\le241,\\
 \|\nabla^2 W\|_{\op}
 &\le\chi_i\|\nabla^2 F_i\|_{\op}
    +2\|\nabla F_i\|\|\nabla\chi_i\|+|F_i|\|\nabla^2\chi_i\|_{\op}\\
 &\le200+2\cdot14\cdot72+4608\pi\le17000.
\end{align*}

\noindent\textbf{4. Dependence on the coordinates.}
Suppose $|z_j|\le1/8$ for all $j>r$.
For $i\ge r+2$, we have $|z_{i-1}|\le1/8$, so both $F_i$ and $\nabla F_i$ vanish.
For $i\le r$, the coordinates after $r$ contribute zero to both $U_i$ and $\nabla U_i$.
Thus all the terms with $i\le r$ in $F$ and $W$, together with their gradients, depend only on the first $r$ coordinates and have zero derivatives in the remaining coordinates.
For $i=r+1$, $U_{r+1}=0$ and $\nabla U_{r+1}=0$.
It follows that
\[
 \chi_{r+1}=1,\qquad \nabla\chi_{r+1}=0,\qquad
 \nabla(F_{r+1}\chi_{r+1})=\nabla F_{r+1}.
\]
In particular, $F_{r+1}\chi_{r+1}=F_{r+1}$.
Thus, the only term involving $z_{r+1}$ cancels in both $F-W$ and $\nabla(F-W)$.
This completes the proof.
\end{proof}

\subsection{From Coordinate Updates to Arbitrary Queries}\label{app:embedding}

An algorithm may change all the coordinates at the first iteration or query a point with a very large norm.
We first bound the norm of the input to the functions in \eqn{eq:chain} and \eqn{eq:mask}.
Then, we hide each of their $K$ coordinates among a group of coordinates in a higher dimensional space.

Let $V\in\R^{d\times K}$ have orthonormal columns $v_1,\ldots,v_K$.
For $x\in\R^d$, define
\begin{align}
 R&=2048\sqrt{K},\qquad
 a(x)=(1+\|x\|^2/R^2)^{-1/2},\qquad
 \rho(x)=a(x)x,\label{eq:projection}\\
 \bar F(x)&=F(V^\top\rho(x))+\frac{\|x\|^2}{64},\qquad
 \bar W(x)=W(V^\top\rho(x)).\label{eq:lift}
\end{align}
The quadratic term prevents an algorithm from obtaining a small gradient simply by taking $\|x\|$ large.

\begin{lemma}\label{lem:lift}
For a universal constant $C_0\ge1$, the functions in \eqn{eq:lift} satisfy
\begin{align*}
 \bar F(0)-\inf_x\bar F(x)&\le C_0 K,\qquad
 \|\nabla\bar F(x)-\nabla\bar F(y)\|\le C_0\|x-y\|,\\
 \|\nabla\bar W(x)\|&\le C_0,\qquad\quad
 \|\nabla\bar W(x)-\nabla\bar W(y)\|\le C_0\|x-y\|.
\end{align*}
Moreover, if $|v_j^\top\rho(x)|<1$ for at least one $j\le K$, then $\|\nabla\bar F(x)\|\ge1/4$.
\end{lemma}

\begin{proof}
The gap bound follows from $|F|\le\pi K$ and the nonnegativity of the quadratic term.
For simplicity, write $a=a(x)$ and denote the Jacobian of $\rho$ by $J(x)$.
Direct calculation gives
\begin{equation}\label{eq:jac}
 \|\rho(x)\|=a\|x\|\le R,\qquad
 \nabla a(x)=-\frac{a^3}{R^2}x,\qquad
 J(x)=aI-\frac{a^3}{R^2}xx^\top
 =a\left(I-\frac{\rho(x)\rho(x)^\top}{R^2}\right).
\end{equation}
The eigenvalue along $x$ is $a^3$ and the remaining eigenvalues are $a$.
Thus $\|J(x)\|_{\op}\le1$ and $\|\rho(x)-\rho(y)\|\le\|x-y\|$.
For any unit vector $u$, differentiating $J(x)$ along $u$ gives
\begin{align*}
 D J(x)[u]
 &=-\frac{a^3\inner{x}{u}}{R^2}I
   +\frac{3a^5\inner{x}{u}}{R^4}xx^\top
   -\frac{a^3}{R^2}(ux^\top+xu^\top),\\
 \|D J(x)[u]\|_{\op}
 &\le\frac{3a^3\|x\|}{R^2}+\frac{3a^5\|x\|^3}{R^4}
 \le\frac6R.
\end{align*}
The last inequality follows from $a\le1$ and $a\|x\|\le R$.
Integrating along the segment between $x$ and $y$ gives $\|J(x)-J(y)\|_{\op}\le6\|x-y\|/R$.

Let $z_x=V^\top\rho(x)$ and $z_y=V^\top\rho(y)$.
By the chain rule,
\begin{equation}\label{eq:lift-grad}
 \nabla\bar F(x)=J(x)V\nabla F(z_x)+\frac{x}{32},\qquad
 \nabla\bar W(x)=J(x)V\nabla W(z_x).
\end{equation}
It follows that $\|\nabla\bar W(x)\|\le241$.
Since $\|z_x-z_y\|\le\|x-y\|$, by \lemref{lem:chain}, we have
\begin{align*}
 \|\nabla\bar F(x)-\nabla\bar F(y)\|
 &\le\|J(x)-J(y)\|_{\op}\|\nabla F(z_x)\|
      +\|\nabla F(z_x)-\nabla F(z_y)\|+\frac{\|x-y\|}{32}\\
 &\le\left(\frac{6\cdot28\sqrt K}{R}+400+\frac{1}{32}\right)\|x-y\|,\\
 \|\nabla\bar W(x)-\nabla\bar W(y)\|
 &\le\|J(x)-J(y)\|_{\op}\|\nabla W(z_x)\|
      +\|\nabla W(z_x)-\nabla W(z_y)\|\\
 &\le\left(\frac{6\cdot241}{R}+17000\right)\|x-y\|.
\end{align*}
Thus, we can take $C_0=20000$.

We next lower bound $\|\nabla\bar F(x)\|$.
For $\|x\|>R$, \eqn{eq:lift-grad} gives
\[
 \|\nabla\bar F(x)\|\ge\frac{\|x\|}{32}-\|\nabla F(z_x)\|
 \ge \frac{R}{32}-28\sqrt K\ge\frac14.
\]
For $\|x\|\le R$, let $z=z_x$ and take the first $j$ with $|z_j|<1$.
Using \eqn{eq:jac} and \eqn{eq:lift-grad}, we obtain
\begin{align*}
 \inner{v_j}{\nabla\bar F(x)}
 &=a\inner{v_j}{V\nabla F(z)}
   -\frac{a}{R^2}\inner{v_j}{\rho(x)}\inner{\rho(x)}{V\nabla F(z)}
   +\frac{\inner{v_j}{x}}{32}\\
 &=a\,\partial_j F(z)-\frac{az_j}{R^2}\inner{z}{\nabla F(z)}+\frac{z_j}{32a}.
\end{align*}
Since $1/\sqrt{2}\le a\le1$, $\|z\|\le R$ and $\partial_j F(z)\le-1/2$, we have
\[
 \|\nabla\bar F(x)\|
 \ge|\inner{v_j}{\nabla\bar F(x)}|
 \ge\frac{1}{2\sqrt2}-\frac{28\sqrt K}{R}-\frac{\sqrt2}{32}>\frac14.
\]
This proves the lemma.
\end{proof}

Set $J=\lceil512 R^2(N+1)\rceil$ and take $d\ge KJ$.
Partition the first $KJ$ coordinates into $K$ disjoint blocks $I_1,\ldots,I_K$ of size $J$.
Independently for each $i$, choose $v_i$ uniformly from the standard basis vectors with indices in $I_i$.
The algorithm can know the blocks but does not know the selected indices.

\begin{lemma}\label{lem:reveal}
Let $0<\gamma\le1$.
In each round, the algorithm chooses a nonempty batch of points.
We then draw a fresh Bernoulli random variable $\xi$ with mean $\gamma$.
At each point $x$ in this batch, the algorithm receives
\begin{equation}\label{eq:reply}
 \bar F(x)+(\xi/\gamma-1)\bar W(x),\qquad
 \nabla\bar F(x)+(\xi/\gamma-1)\nabla\bar W(x).
\end{equation}
If $N\le K/(8\gamma)$, for every randomized algorithm using at most $N$ gradient evaluations, there exists a fixed $V$ such that the output $X$ satisfies
\begin{equation}\label{eq:hidden}
 \pp\{\|\nabla\bar F(X)\|\ge1/4\}\ge3/4.
\end{equation}
\end{lemma}

\begin{proof}
We run an auxiliary procedure with the same $V$, Bernoulli variables and internal randomness as the actual algorithm.
The auxiliary procedure uses only the first $r$ columns of $V$, starting with $r=0$.
In each round, we do the following.
\begin{enumerate}
 \item The algorithm selects its query points using the previous auxiliary replies.
 \item Draw $\xi$ and let $r'=\min\{K,r+\xi\}$.
 If $r'=r+1$, reveal $v_{r+1}$ to the auxiliary procedure.
 \item Compute \eqn{eq:reply} using \eqn{eq:lift} and \eqn{eq:lift-grad}, replacing the columns of $V$ after $r'$ by zero.
 Set $r=r'$ for the next round.
\end{enumerate}
We use the same $r'$ for the entire batch, without inspecting the remaining columns.

Fix an auxiliary query $x$ just before the draw of $\xi$, when $r$ columns have been used.
Given the internal randomness, the previous Bernoulli variables and these $r$ columns, $x$ is fixed, while each remaining $v_j$ is uniform in its block.
For $j>r$, we have
\[
 \pp\{|v_j^\top\rho(x)|>1/8\}
 =\frac{1}{J}\sum_{l\in I_j}\mathbf{1}\{|\rho(x)_l|>1/8\}
 \le\frac{64}{J}\sum_{l\in I_j}|\rho(x)_l|^2.
\]
Summing over the disjoint blocks yields
\begin{equation}\label{eq:miss}
 \pp\{\text{some }j>r\text{ satisfies }|v_j^\top\rho(x)|>1/8\}
 \le\frac{64}{J}\|\rho(x)\|^2\le\frac{64R^2}{J}.
\end{equation}
The same argument applies to the auxiliary output, with $r$ equal to the final number of used columns.
The probability in \eqn{eq:miss} is computed without conditioning on whether earlier queries satisfied the desired inequalities.
Taking expectation and applying the union bound over at most $N$ queried points and one output, we obtain
\begin{equation}\label{eq:allpoints}
 \pp\{\text{at least one violation in the auxiliary procedure}\}
 \le\frac{64R^2(N+1)}{J}\le\frac18.
\end{equation}

We next show that when there is no violation, the auxiliary and actual replies agree in every round.
Suppose they agree up to the previous round.
The current query points are then the same.
If $r=K$, all columns are already available.
Otherwise, for each current point $x$, all the coordinates of $V^\top\rho(x)$ after $r$ are at most $1/8$ in absolute value.
\begin{itemize}
 \item If $\xi=0$, the oracle returns the value and gradient of $\bar F-\bar W$.
 By the last property of \lemref{lem:chain}, both can be computed using the first $r$ columns alone.
 \item If $\xi=1$, the same property shows that the values and gradients of $\bar F$ and $\bar W$ can be computed with the first $r+1$ columns.
 The auxiliary procedure uses exactly these columns.
\end{itemize}
Indeed, the quadratic term in \eqn{eq:lift} and $J(x)$ in \eqn{eq:lift-grad} use no columns of $V$.
Thus all replies and the outputs agree by induction.

There are at most $N$ fresh samples.
We can generate $N$ Bernoulli variables in advance and ignore the unused ones.
By Markov's inequality,
\begin{equation}\label{eq:reveal-count}
 \pp\{\text{all }K\text{ columns are used}\}
 \le\pp\left\{\sum_{t=1}^N\xi_t\ge K\right\}
 \le\frac{N\gamma}{K}\le\frac18.
\end{equation}
Combining \eqn{eq:allpoints} and \eqn{eq:reveal-count}, with probability at least $3/4$, the two outputs coincide and at least one coordinate of $V^\top\rho(X)$ has absolute value at most $1/8$.
By \lemref{lem:lift}, $\|\nabla\bar F(X)\|\ge1/4$ on this event.
This probability includes the randomness of $V$.
Averaging over its finitely many possible choices shows that there exists a fixed $V$ satisfying \eqn{eq:hidden}.
\end{proof}

\subsection{Choice of the Problem Parameters}\label{app:scaling}

\begin{proof}[Proof of \thmref{thm:lower}]
Let $N$ be the gradient budget.
Recall that $D=L\Df/\eps^2\ge1$ and $m=(\sigma/\eps)^h$.
We give separate instances for $1+m$, $D$ and $D\min\{m,(L_\sigma/L)m^{1/q}\}$.

\noindent\textbf{Scaling the construction.}
Let $a=16\eps$.
For a positive number $\lambda$, a positive integer $K$ and $\xi$ as in \lemref{lem:reveal}, define
\begin{equation}\label{eq:sample-loss}
 f(x;\xi)=a\lambda\left[\bar F(x/\lambda)+(\xi/\gamma-1)\bar W(x/\lambda)\right].
\end{equation}
Since $\E[\xi]=\gamma$, taking expectation and differentiating the two possible sample functions gives
\[
 f(x)=a\lambda\bar F(x/\lambda),\qquad
 \nabla f(x)=a\nabla\bar F(x/\lambda),\qquad
 \nabla f(x;\xi)=a\nabla\bar F(x/\lambda)+a(\xi/\gamma-1)\nabla\bar W(x/\lambda).
\]
Thus the stochastic gradient is unbiased and is the gradient of a sample loss.
By \lemref{lem:lift}, we have
\begin{equation}\label{eq:scaled-smooth}
 f(0)-\inf_x f(x)\le C_0a\lambda K,\qquad
 \|\nabla f(x)-\nabla f(y)\|\le(C_0a/\lambda)\|x-y\|.
\end{equation}
For any $r\in[1,2]$, the triangle inequality gives
\begin{align}
 \big(\E[|\xi/\gamma-1|^r]\big)^{1/r}
 &\le\big(\E[|\xi/\gamma|^r]\big)^{1/r}+1
 =\gamma^{1/r-1}+1\le2\gamma^{1/r-1}.\label{eq:coin}
\end{align}
Applying \eqn{eq:coin} with $r=p$ and $r=q$, respectively, gives
\begin{align}
 \big(\E[\|z(x;\xi)\|^p]\big)^{1/p}
 &=a\big(\E[|\xi/\gamma-1|^p]\big)^{1/p}\|\nabla\bar W(x/\lambda)\|
 \le 2C_0a\gamma^{-1/h},\label{eq:scaled-p}\\
 \big(\E[\|z(x;\xi)-z(y;\xi)\|^q]\big)^{1/q}
 &=a\big(\E[|\xi/\gamma-1|^q]\big)^{1/q}
    \|\nabla\bar W(x/\lambda)-\nabla\bar W(y/\lambda)\|
 \le \frac{2C_0a}{\lambda}\gamma^{1/q-1}\|x-y\|.\label{eq:scaled-q}
\end{align}
The same $\xi$ is used at both points in \eqn{eq:scaled-q}.
When $\gamma=1$, the two noise terms are exactly zero.

To simulate \eqn{eq:sample-loss}, query $x/\lambda$ for each point $x$ in the batch.
Multiply the value in \eqn{eq:reply} by $a\lambda$ and the gradient by $a$.
Applying \lemref{lem:reveal} to the output $X/\lambda$ gives, for $N\le K/(8\gamma)$ and some fixed $V$,
\begin{equation}\label{eq:consequence}
 \pp\{\gn{X}\ge 4\eps\}
 =\pp\{\|\nabla\bar F(X/\lambda)\|\ge1/4\}\ge3/4.
\end{equation}

\medskip
\noindent\textbf{1. The term $1+m$.}
Set
\begin{equation}\label{eq:gamma}
 \frac{1}{\gamma}=\max\left\{1,\left(\frac{\sigma}{2C_0a}\right)^h\right\}
 =\max\left\{1,\frac{m}{(32C_0)^h}\right\}.
\end{equation}
In particular, $\gamma=1$ when $\sigma=0$.
For $d\ge128$ and $j\in\{1,\ldots,d\}$, let $e_j$ be the $j$th standard basis vector and define
\[
 f_j(x;\xi)=\frac L2\|x\|^2+\sqrt{2}\eps\frac{\xi}{\gamma}\inner{e_j}{x}.
\]
We have
\[
 \nabla f_j(x)=Lx+\sqrt{2}\eps e_j,\qquad
 \nabla f_j(x;\xi)=Lx+\sqrt{2}\eps(\xi/\gamma)e_j.
\]
The objective is $L$-smooth and satisfies $f_j(0)-\inf_x f_j(x)=(\sqrt{2}\eps)^2/(2L)=\eps^2/L\le\Df$.
When $\gamma<1$, it follows from \eqn{eq:coin} and \eqn{eq:gamma} that
\[
 \big(\E[\|\nabla f_j(x;\xi)-\nabla f_j(x)\|^p]\big)^{1/p}
 \le 2\sqrt{2}\eps\gamma^{-1/h}\le 2C_0a\gamma^{-1/h}=\sigma.
\]
When $\gamma=1$, the noise is zero.
In both cases, the noise is independent of the query point, so that \asmref{as:diff} holds with $L_\sigma=0$.

Suppose $N\le1/(8\gamma)$.
With probability at least $1-N\gamma\ge7/8$, all the first $N$ Bernoulli variables are zero.
On this event, every query at $x$ returns $(L\|x\|^2/2,Lx)$ for every $j$.
Thus the output is independent of $j$.
For any fixed output $x\ne0$, at most nine indices satisfy $|x_j|\ge\|x\|/3$, since $\sum_j x_j^2=\|x\|^2$.
For every remaining $j$, we have
\begin{align*}
 \|\nabla f_j(x)\|^2
 &=L^2\|x\|^2+2\sqrt{2}\eps Lx_j+2\eps^2\\
 &=\left(L\|x\|+\sqrt{2}\eps\frac{x_j}{\|x\|}\right)^2
     +2\eps^2\left(1-\frac{x_j^2}{\|x\|^2}\right)\\
 &>2\eps^2(1-1/9)=(4\eps/3)^2.
\end{align*}
For $x=0$, this bound holds for all $j$.
Choosing $j$ uniformly and then fixing the worst choice gives
\[
 \max_{1\le j\le d}\pp\{\|\nabla f_j(X)\|>4\eps/3\}
 \ge\frac78\left(1-\frac9d\right)>\frac34.
\]
By \eqn{eq:gamma}, $1/\gamma\ge (1+m)/(2(32C_0)^h)$.
This proves the desired bound for $N\le c_p(1+m)$.
In fact, $\nabla f_j(X)=LX+\nabla f_j(0)$.
Any estimate of $\nabla f_j(0)$ with error at most $\eps$ gives a point with gradient norm at most $\eps$ by taking $X$ equal to the negative estimate divided by $L$.

\medskip
\noindent\textbf{2. The term $D$.}
Take $\gamma=1$ in \eqn{eq:sample-loss} and set $\lambda=C_0a/L$.
The gradient noise is zero.
If $D\ge256C_0^2$, let
\[
 K=\left\lfloor\frac{\Df}{C_0a\lambda}\right\rfloor
   =\left\lfloor\frac{D}{256C_0^2}\right\rfloor
   \ge\frac{D}{512C_0^2}.
\]
Then \eqn{eq:scaled-smooth} implies \asmref{as:obj}.
Applying \eqn{eq:consequence} gives the desired result for $N\le D/(4096C_0^2)$.
If $D<256C_0^2$, this range contains only $N=0$, which is already covered by the first instance.

\medskip
\noindent\textbf{3. The term $D\min\{m,(L_\sigma/L)m^{1/q}\}$.}
If $L_\sigma=0$, this term vanishes.
For $L_\sigma>0$, use \eqn{eq:sample-loss} with $\gamma$ in \eqn{eq:gamma} and choose
\begin{equation}\label{eq:distance}
 \lambda=\max\left\{\frac{C_0a}{L},\frac{2C_0a}{L_\sigma}\gamma^{1/q-1}\right\},\qquad
 K_*=\frac{\Df}{C_0a\lambda}.
\end{equation}
The two terms in the maximum guarantee the smoothness bound in \eqn{eq:scaled-smooth} and the noise difference bound in \eqn{eq:scaled-q}, respectively.
If $\gamma<1$, the right hand side of \eqn{eq:scaled-p} is exactly $\sigma$ by \eqn{eq:gamma}.
If $\gamma=1$, the noise is zero.
We further have
\begin{align}
 \frac{K_*}{\gamma}
 &=\frac{\Df}{C_0a\gamma}
  \min\left\{\frac{L}{C_0a},\frac{L_\sigma}{2C_0a}\gamma^{1-1/q}\right\}
 =\frac{D}{256C_0^2}
  \min\left\{\gamma^{-1},\frac{L_\sigma}{2L}\gamma^{-1/q}\right\}\notag\\
 &\ge\frac{D}{256C_0^2}
  \min\left\{\frac{m}{(32C_0)^h},\frac{L_\sigma}{2L}\frac{m^{1/q}}{(32C_0)^{h/q}}\right\}
 \ge c_{p,q}D\min\left\{m,\frac{L_\sigma}{L}m^{1/q}\right\}.\label{eq:joint}
\end{align}
If $K_*\ge1$, we take $K=\lfloor K_*\rfloor\ge K_*/2$.
This choice ensures $C_0a\lambda K\le\Df$.
It follows from \eqn{eq:consequence} that the desired probability bound holds for $N\le K_*/(16\gamma)$.
If $K_*<1$, we have $K_*/(16\gamma)<1/(8\gamma)$, which is covered by the first instance.
Thus \eqn{eq:joint} gives the desired lower bound for the third term in both cases.

Finally, choose $d$ large enough for all three instances.
The largest of $1+m$, $D$ and $D\min\{m,(L_\sigma/L)m^{1/q}\}$ is at least $B(\eps)/3$.
Taking the instance for this term and decreasing $c_{p,q}$ if necessary completes the proof.
\end{proof}

\end{document}